\documentclass[12pt]{article}
\usepackage[T1]{fontenc}
\usepackage[utf8]{inputenc}
\usepackage{amsthm}
\usepackage{amssymb, url}
\usepackage{amsmath}
\usepackage{amsfonts}
\usepackage{graphicx}
\usepackage{xcolor}
\definecolor{darkgreen}{rgb}{0.0, 0.6, 0.0}
\definecolor{revcolor}{rgb}{0.60, 0.00, 0.50}

\usepackage{float}
\usepackage{multicol}
\usepackage{subcaption}
\usepackage{multirow}
\usepackage[margin=1in]{geometry}
\usepackage{comment}

\newtheorem{theorem}{Theorem}[section]

\newtheorem{proposition}[theorem]{Proposition}

\newenvironment{keywords}
  {\par\smallskip\noindent\textbf{Keywords.}\enspace\ignorespaces}
  {\par}

\newenvironment{MSCcodes}
  {\par\smallskip\noindent\textbf{2020 Mathematics Subject Classification.}\enspace\ignorespaces}
  {\par}
  
\usepackage{graphicx, multirow,comment}
\usepackage{algorithm}
\usepackage{algpseudocode}
\usepackage{amsmath,amsfonts,amscd,amssymb,bm,cite,float,pifont}
\usepackage{booktabs}
\usepackage{mathrsfs,listings,url}
\usepackage{graphicx}
\usepackage{subcaption}
\usepackage{xcolor}
\usepackage[titletoc,page]{appendix}
\usepackage{placeins}
\graphicspath{{./Figures/}}

\title{Optimization-based invariant preservation in high-order discontinuous Galerkin discretizations for the generalized Korteweg--de Vries equation}
\author{Rui Fang, Yulong Xing}
\date{}

\begin{document}

\maketitle

\begin{abstract}
We design optimization-based corrections to preserve invariants for implicit-explicit local discontinuous Galerkin (LDG) discretization of the generalized Korteweg--de Vries equation. We formulate the correction as an optimization problem to minimize the distance from the LDG solution subject to constraints on exact conservation of the discrete invariants (mass, energy or Hamiltonian). We first derive a closed-form expression to enforce both the mass and energy constraints, and also develop the Davis-Yin splitting (DYS) algorithm for mass-Hamiltonian conservation. 
To preserve mass, energy, and the Hamiltonian simultaneously, we use the closed-form mass-energy correction together with the Hamiltonian constraint in DYS. 
We also develop a correction based on the alternating direction method of multipliers for preserving all three invariants. 
For smooth solutions, we show that the closed-form projection retains the spatial approximation order and won't affect the accuracy of the baseline method.
Numerical experiments with \textit{cnoidal-wave} and \textit{solitary-wave} solutions show that corrections enforce the prescribed conservation laws and retain the convergence order of the underlying LDG discretization.  
In the long time simulations, the corrections can reduce the damping of wave amplitude and keep the wave profile much closer to the exact solution when compared with the uncorrected method. 
The closed-form mass-energy correction adds approximately 5\% additional CPU time. Numerical results also show that applying corrections only every few time steps reduces the cost and can restore the prescribed conservation properties at the correction steps.
\end{abstract}



\section{Introduction}
The generalized Korteweg--de Vries (gKdV) equation on a periodic domain \(\Omega=[a,b]\) is given by
\begin{equation}
u_t+f(u)_x+\epsilon u_{xxx} = 0,
\qquad x\in\Omega,\quad t>0,
\label{Gkdv}
\end{equation}
with the initial condition $u(x,0)=u_0(x)$ and periodic boundary conditions. Here, $\epsilon$ is the dispersion coefficient, and the function $f$ describes the nonlinear effects. 
 The classical KdV equation corresponds to (\ref{Gkdv}) with $\epsilon=1$ and $f(u)=3u^2$. 
 
The KdV equation and its generalizations arise in modeling physical nonlinear wave propagation, with applications including shallow-water waves, plasma, and stratified fluids \cite{Zabusky_Galvin_1971,Crighton1995,helfrich2006long}. The balance between nonlinear steepening and dispersive spreading produces coherent traveling waves, including solitary and cnoidal waves \cite{Benjamin_1972,BenjaminLighthill1954,BonaChenKarakashianXing2013}. Numerical dissipation may disrupt the balance and degrade numerical accuracy. Accurately capturing waves profiles over long time requires control of both amplitude and phase errors, which is important in the design of numerical schemes.

Sufficiently smooth periodic solutions of the gKdV equation admit infinitely many conservation laws, with the first three conserved quantities being their mass, energy, and Hamiltonian. We consider $f(u)=u^2/2$, and these three quantities are given by
\begin{equation}\label{eq:ConservedQuantities}
\mathcal{M}(u)=\int_\Omega u\,dx,
\qquad
\mathcal{E}(u)=\int_\Omega u^2\,dx,
\qquad
\mathcal{H}(u)=\int_\Omega
\left(\frac{\epsilon}{2}u_x^2-\frac{1}{6}u^3\right)\,dx,
\end{equation}
respectively. 
Conservation properties play an important role in the long-time dynamics of these equations. Preserving the conserved quantities at the discrete level is one approach to prevent the accumulation of the numerical errors and provide accurate long-time simulations. 
Conservative numerical methods designed to maintain such invariants have been developed for a broad class of partial differential equations (PDEs) in the literature, including the nonlinear Schr\"odinger, Benjamin-Bona-Mahony, elastic wave, nonlinear Dirac, and other Hamiltonian PDEs \cite{besse2021energy, GX2021,LiGongZhang2021,LXC2020,zhang2019,CUI2021106770,AKRIVIS2025113974,BaiHuLi2024,YangXing2022,SunXing2020}.

Many numerical methods have been developed for the KdV-type equations, including finite difference, finite element, discontinuous Galerkin (DG) and Fourier-based spectral methods \cite{Furihata1999,Winther1980,ArnoldWinther1982,YanShu2002,BonaChenKarakashianXing2013,YiHuangLiu2013,SHI2026129620,Yang2022}. Furihata \cite{Furihata1999} developed a finite difference method preserving a discrete Hamiltonian. Conservative methods preserving both mass and energy were studied in \cite{CuiMao2007,BonaChenKarakashianXing2013,karakashian2016}. Minjeaud and Pasquetti \cite{minjeaud2018high} used a $L^2$ projection to preserve these two invariants in the $C^0$ spectral element method. Liu and Yi \cite{LIU2016776} developed a DG method that preserves mass and the Hamiltonian. Recently, there have been studies on the simultaneous preservation of mass, energy, and Hamiltonian. Chen, Dong, and Pereira \cite{ChenDongPereira2022} enforce all three invariants by solving for penalty parameters in the numerical fluxes together with the DG solution. Zheng and Xu \cite{ZhengXu2026} combine an LDG formulation with Lagrange multipliers and implicit spectral deferred correction to obtain a high-order fully discrete method that preserves mass, energy, and the Hamiltonian. Ranocha and Ketcheson \cite{RanochaKetcheson2026} use a Fourier Galerkin semi-discretization which conserves all three quantities spatially, and introduce temporal discretizations based on a combination of projection and relaxation to preserve them at the fully discrete level.

In this paper, we formulate the preservation of discrete invariants for the gKdV equation by constrained optimization. 
Optimization-based approaches have recently been used to impose desired properties on numerical solutions.
One advantage is that desired properties can be enforced separately from the underlying numerical discretization, which provides flexibility in the choice of baseline schemes and an efficient way to incorporate additional constraints. 
It has been studied to enforce bounds in remapping and transport \cite{BOCHEV20141113} and to enforce positivity and invariant-domain preservation in high-order numerical methods \cite{LiuBuzzardZhang2024,LiuHuTaitanoZhang2025,LiuMilesisShuZhang2026}. 

The main contribution of this work is an optimization-based framework for enforcing selected discrete invariants at time levels. The baseline scheme can be any numerical methods, and in this paper, we choose the local discontinuous Galerkin (LDG) method combined with implicit-explicit (IMEX) time discretization.  
This baseline method conserves mass, but cannot preserve the energy and Hamiltonian. 
An optimization-based correction are introduced to seek the DG piecewise polynomial function closest to the baseline numerical solution that satisfies the constraints to restore these invariants. 
The mass and energy constraints admit a closed-form correction. To conserve mass, energy and the Hamiltonian, which imposes a linear mass constraint and generally nonconvex level sets for the energy and Hamiltonian, we develop Davis-Yin splitting (DYS) \cite{DavisYin2017} and alternating direction method of multipliers (ADMM) iterations to solve the optimization problem. 

For smooth solutions, we prove that the closed-form correction can retain the $O(h^{k+1})$ $L^2$ spatial approximation order of the baseline LDG method. Numerical experiments demonstrate the convergence rate, computational time, and conservation properties of the optimization methods for both \textit{cnoidal} and \textit{solitary} wave solutions and for different numerical fluxes and polynomial degrees. 
Long-time simulations illustrate that the optimization-based corrections can significantly reduce the numerical error of the uncorrected IMEX-LDG method and faithfully capture the shape of the wave over long time. The results demonstrate that the optimization-based corrections are effective and computationally efficient, even when applied at selected time steps. 

Section \ref{sec:discrete} introduces the baseline discretization for the gKdV equation. Section \ref{sec:optimization} presents the optimization-based correction methods and the accuracy analysis. Section 4 provides numerical experiments and conclusions are given in Section 5.

\section{Fully discrete numerical schemes}\label{sec:discrete} 
We introduce the fully discrete LDG schemes for the gKdV equation used as baselines for the invariant-optimization procedure developed in Section \ref{sec:optimization}.
We first present the semi-discrete LDG methods and specify the choice of numerical fluxes that will lead to energy-dissipative or energy-conserving properties. Two temporal discretizations, an IMEX method and an implicit-midpoint method, will then be discussed. 
Together, these will form two fully discrete numerical methods, one serving as a baseline method and the other being an energy-conserving reference scheme. 

\subsection{Notation and preliminaries}\label{sec:notation}
Let $a=x_{1/2}, x_{3/2},\ldots, x_{N+1/2}=b$ be a partition of the domain $\Omega = [a,b]$, and define the mesh 
\begin{equation*}
\mathcal T_h=\{I_j\}_{j=1}^{N},
\qquad
I_j=(x_{j-\frac{1}{2}},x_{j+\frac{1}{2}}).
\end{equation*} 
We denote by $\{ x_{j+1/2}\}_{j=0}^{N}$ the set of all mesh nodes. 
We set the center of each element as $x_j:=(x_{j-1/2}+x_{j+1/2})/2$.
Let $h_{j}:= x_{j+1/2} - x_{j-1/2}$ be the length of $j$-th element and we set the maximum size as $\displaystyle h = \max_{1 \leq j \leq N} h_j$. 

We denote by $L^{2}(\mathcal{T}_{h})$ the function space that consists all function $v$ such that $v \in L^{2}(I_j)$ for all $j$. 
Let \(V_h^k\) denote the discontinuous finite element space of piecewise
polynomials of degree at most $k$ such that
\begin{align*}
    V_{h}^k = \big\{ v_{h}: v_{h}|_{I_j} \in P^k(I_j), \  j=1,\ldots,N\big\},
\end{align*}
where $P^k(I_j)$ is the space of polynomials of degree at most $k$ on $I_j$.
For any $v\in V_h^k$, we use $v_{j+1/2}^-=v(x_{j+1/2}^-)$ and $v_{j+1/2}^+=v(x_{j+1/2}^+)$ to denote traces from the left and right, respectively. To impose periodic boundary conditions, we set $v_{1/2}^-:=v_{N+1/2}^-$, $v_{N+1/2}^+:=v_{1/2}^+$. The average of $v$ at node $x_{j+{1}/{2}}$ is defined by
\begin{gather*}
    \{v \}_{j+\frac{1}{2}}:= \frac{1}{2} \big( v_{j+\frac{1}{2}}^- + v_{j+\frac{1}{2}}^+ \big).
\end{gather*} 
For functions $u,v\in L^{2}(\mathcal{T}_{h})$, we define the inner product
\[(u,v) := \sum_{j=1}^{N} (u,v)_{I_j} = \sum_{j=1}^{N} \int_{I_j} uv dx.\]
For functions $u,v\in V_h^k$ and the unit vector $n$ normal to $I_j$ with $n(x_{j+1/2}^{-}) = 1$ and $n(x_{j-1/2}^{+}) = -1$, we define the boundary pairing
\begin{align*}
    \langle u, vn \rangle &:=  \sum_{j=1}^{N} \langle u, vn \rangle_{\partial{I_j}}
    = \sum_{j=1}^{N}  u_{j+\frac{1}{2}}^{-} v_{j+\frac{1}{2}}^{-} - u_{j-\frac{1}{2}}^{+} v_{j-\frac{1}{2}}^{+}.
\end{align*}

On the reference element \(\widehat I=[-{1}/{2},{1}/{2}]\), we consider the monomial basis $\widehat\phi_\ell(\xi)=\xi^\ell$, $\ell=0,\ldots,k$, with $\xi=(x-x_j)/h_j$.
Under the affine mapping $x=x_j+h_j\xi$, the DG approximation $u_h\in V_h^k$ is written as
\begin{equation}
u_h(x)|_{I_j} =
\sum_{\ell=0}^{k}u_{j}^\ell \widehat\phi_\ell(\xi),
\end{equation}
where $u_{j}^\ell$ are the local DG coefficients. We collect the coefficients into the local vectors $\mathbf U_j$ and define the global coefficient vector $\mathbf U_h$ by
\begin{equation}
    \mathbf U_h = (\mathbf U_1^\top, \ldots, \mathbf U_N^\top)^\top \in \mathbb{R}^{N(k+1)},
    \qquad 
    \mathbf U_j = (u_{j}^{0}, \ldots, u_{j}^{k})^\top \in \mathbb{R}^{k+1}.
\end{equation} 

The reference mass matrix is defined by
\begin{equation}
(M_{\mathrm{ref}})_{i\ell}
=
\int_{\widehat I}
\widehat\phi_i(\xi)\widehat\phi_\ell(\xi)\,d\xi.
\end{equation}
The element and global mass matrices are given by
\begin{equation}
    M_j = h_j M_{\mathrm{ref}}, \quad j=1,\ldots,N, \quad M= \text{diag}(M_1,\ldots, M_N),
\end{equation}
which are symmetric positive definite.
We also define the mass vector
\begin{equation}
    \textbf{m}= (m_1^\top, \ldots, m^\top_N)^\top \in \mathbb{R}^{N(k+1)}, 
\end{equation}
where each $m_j \in \mathbb{R}^{k+1}$ has components 
\begin{equation}
    (m_j)^\ell=h_j\int_{\widehat I} \widehat\phi_\ell(\xi)\,d\xi.
\end{equation}
For a coefficient vector $\mathbf v \in\mathbb R^{N(k+1)}$, we define the Euclidean
and mass-matrix norms, respectively, by
\[
\|\mathbf v\| := (\mathbf v^\top \mathbf v)^{1/2},
\qquad
\|\mathbf v\|_M := (\mathbf v^\top M\mathbf v)^{1/2}.
\]
In particular, $\|U_h\|_M=\|u_h\|_{L^2(\Omega)}$.

We define the discrete mass and energy, respectively, by
\begin{align}
    \mathcal M(u_h)
&
= \int_\Omega u_h dx = \mathbf m^\top \mathbf U_h =: M_h(\mathbf U_h),  \label{discrete-mass} \\
\mathcal E(u_h)
 &
 = \int_\Omega u_h^2 dx = \mathbf U_h^\top M\mathbf U_h =: E_h(\mathbf U_h). \label{discrete-energy} 
\end{align}

To define the discrete Hamiltonian, we introduce two derivative representations: the elementwise local derivative, and the weak LDG derivative incorporating numerical flux contributions.
For the elementwise local derivative, we define the local derivative matrix $D_{\mathrm{loc}}$ and the block-diagonal volume derivative matrix $D_{\mathrm{vol}}$ by
\begin{equation}
D_{\mathrm{vol}} =\operatorname{diag}(D_{\mathrm{loc}},\ldots,D_{\mathrm{loc}}), 
\quad 
(D_{\mathrm{loc}})_{i\ell}
=
\int_{\widehat I}
\widehat\phi_i(\xi)
\frac{d\widehat\phi_\ell}{d\xi}(\xi)\,d\xi,
\quad i,\ell=0,\ldots,k.
\end{equation}
Thus, we set the elementwise local derivative as
\begin{equation}
Q_h^{\mathrm{loc}}:=D_{\mathrm{vol}}.
\end{equation}
The global LDG derivative matrix $Q_h^{\mathrm{glob}}$ incorporates the coupling between neighboring elements through the chosen numerical flux, with its weak-form definition given in Section~\ref{constraints}.

To evaluate the integrals in the numerical methods and also discrete conserved quantities \eqref{eq:ConservedQuantities}, we use an \(n_g\)-point Gauss–Legendre quadrature rule on the reference element $\widehat I$, with nodes $\xi_g$ and weights $w_g$, $g=1,\ldots,n_g$. We choose $2n_g-1\ge 3k$ so that the polynomial integrands are integrated exactly.

For a fixed choice of $Q_h \in \{Q_h^{\mathrm{loc}}, Q_h^{\mathrm{glob}}\}$,
we define the discrete Hamiltonian with cubic potential by
\begin{equation}
    \begin{aligned}
&\mathcal H (u_h)
=\int_\Omega \left(\frac{\varepsilon}{2} (u_h)_x^2 -\frac16 u_h^3\right) dx \\
&
\approx H_h(U_h)
:=
\frac{\varepsilon}{2}
\mathbf U_h^\top Q_h^\top M^{-1}Q_h\mathbf U_h
-\frac16
\sum_{j=1}^{N}h_j
\sum_{g=1}^{n_g}w_g
\left(
\sum_{\ell=0}^{k}
u_{j,\ell}\widehat\phi_\ell(\xi_g)
\right)^3.
    \end{aligned}
\label{discrete_Hamiltonian}
\end{equation}
 
\subsection{Semi-discrete LDG method}
To apply the LDG method, we first rewrite the gKdV equation as a system of first-order equations by introducing the auxiliary variables $p$ and $q$, and rewrite (\ref{Gkdv}) as
\[
u_t+f(u)_x+\epsilon p_x=0, \qquad p=q_x, \qquad q=u_x.
\]

We approximate $(u,q,p)$ by the semi-discrete LDG solutions $(u_h,q_h,p_h)\in (V_h^k)^3$. 
Given $u_h$, the auxiliary approximations \(q_h\) and \(p_h\) are defined by
\begin{subequations}\label{eq:ldg-spatial}
\begin{align}
(q_h,v)
+(u_h,v_x)
-\langle\widehat u_h,vn\rangle
&=0,\label{ldg_qh}
\\
(p_h,z)
+(q_h,z_x)
-\langle\widehat q_h,zn\rangle
&=0,\label{ldg_ph}
\end{align}
\end{subequations}
for all \(v,z\in V_h^k\). Here $\widehat u_h$ and $\widehat q_h$ are numerical fluxes to approximate the interface values of $u$ and $q$, respectively.

The semi-discrete LDG method can be written as the following weak form:
\begin{equation}
(\partial_t u_h, w)
=
\mathcal N_h(u_h,w)
+\epsilon \mathcal L_h(u_h, w),
\label{eq:semidiscrete}
\end{equation}
where the nonlinear convection operator \(\mathcal N_h\) and the linear dispersion operator \(\mathcal L_h\), approximating the weak forms of \(-\partial_x f(u)\) and \(-\epsilon\partial_x^3u\), respectively, are defined by
\begin{subequations}\label{eq:ldg-operators}
\begin{align}
\mathcal N_h(u_h,w)
&=
(f(u_h),w_x)
-\langle\widehat f(u_h),wn\rangle,
\\
\mathcal L_h(u_h,w)
&=
(p_h,w_x)
-\langle\widehat p_h,wn\rangle, \label{eq:ldg-operators_b}
\end{align}
\end{subequations}
for all \(w\in V_h^k\). 
Here the variable $p_h$ in \eqref{eq:ldg-operators_b} are computed from $u_h$ via \eqref{eq:ldg-spatial}.

For the numerical flux $\widehat f(u_h)$ of the nonlinear term \(f(u)_x\), we consider the following two possible choices:

\paragraph{Upwind flux}
The upwind flux is defined by
\begin{equation}
\widehat f^{\,\mathrm{up}}(u^-_h,u^+_h)=f(u^-_h),
\label{eq:upwind-flux}
\end{equation}
as the solution $u$ is always positive. 

\paragraph{Conservative flux} For $f(u)=u^p$, where $p\geq 1$ is an integer, the energy conservative numerical flux is given by
\begin{equation}
\widehat f^{\,\mathrm{ec}}(u^-_h,u^+_h)
=\frac{1}{p+1}\sum_{k=0}^p (u^-_h)^{p-k} (u^{+}_h)^k.
\label{eq:general-entropy-conservative-flux}
\end{equation}
In particular, for \(f(u)=u^2/2\), the corresponding flux is 
\begin{equation}
\widehat f^{\,\mathrm{ec}}(u^-_h,u^+_h)
=
\frac{(u^-_h)^2+u^-_h u^+_h +(u^+_h)^2}{6}.
\label{eq:entropy-conservative-flux}
\end{equation}

Similarly, for the set of numerical fluxes $(\widehat u_h, \widehat p_h, \widehat q_h)$ of the dispersive term, we consider the following two choices:

\paragraph{Central flux}
The central fluxes are given by
\begin{equation}
\widehat u_h=\{u_h\},
\qquad
\widehat q_h=\{q_h\},
\qquad
\widehat p_h=\{p_h\}.
\label{eq:central-dispersive-flux}
\end{equation}

\paragraph{Alternating flux}
The alternating numerical fluxes \cite{YanShu2002} are
\begin{equation}
\widehat u_h=u^-_h,
\qquad
\widehat q_h=q^+_h,
\qquad
\widehat p_h=p^+_h.
\label{eq:alternating-dispersive-flux}
\end{equation}

\subsection{Energy dissipative LDG scheme with third-order IMEX method}
Temporal discretization is needed for the semi-discrete methods \eqref{eq:ldg-spatial}-\eqref{eq:semidiscrete}. 
Explicit methods may be subject to a severe time step restriction due to the dispersive term, and one popular choice is the IMEX scheme that treats the nonlinear convection term explicitly and the linear dispersive term implicitly. 

Let $\Delta t_n=t_{n+1}-t_n$, and
let $A^E=(a_{ij}^E), A^I=(a_{ij}^I), b^E, b^I,c$ denote the explicit and implicit Butcher coefficients of the IMEX method. 
In this paper, we consider the third-order IMEX scheme ARK3(2)4L[2]SA of Kennedy and Carpenter~\cite{KennedyCarpenter2003}. Given $u^n_h \in V_h^k$, the inner stage approximations
\(u_h^{(i)}\in V_h^k\), $i=1,\ldots,s$, satisfy, 
\begin{align}
(u_h^{(i)},w)
&-\epsilon \Delta t_n a^I_{ii}
\mathcal{L}_h (u_h^{(i)},w)  \notag
\\
& =(u_h^n,w)
+ \Delta t_n\sum_{j<i}a^E_{ij} \mathcal{N}_h(u_h^{(j)},w)
+\epsilon \Delta t_n\sum_{j<i}a^I_{ij} \mathcal{L}_h (u_h^{(j)},w), 
\label{eq:imex-stage-weak}
\end{align}
for all test functions $w\in V_h^k$.
For every stage $i$, the corresponding auxiliary functions
$q_h^{(i)},p_h^{(i)}\in V_h^k$ are determined by
\begin{subequations}\label{eq:imex-stage-auxiliary}
\begin{align}
(q_h^{(i)},v)
+(u_h^{(i)},v_x)
-\langle\widehat{u}_h^{(i)},vn\rangle
&=0, \label{q_eqn}
\\
(p_h^{(i)},z)
+(q_h^{(i)},z_x)
-\langle\widehat{q}_h^{(i)},zn\rangle
&=0,\label{p_eqn}
\end{align}
\end{subequations}
for all $v, z \in V_h^k$. 
After all inner stages are computed, the IMEX update $u^{n+1}_h$ satisfies
\begin{equation}
(u_h^{n+1},w)
=(u_h^n,w)
+\Delta t_n\sum_{i=1}^{s}
\left(
b_i^E \mathcal N_h(u_h^{(i)},w)
+b_i^I \mathcal L_h(u_h^{(i)},w)
\right),
\label{eq:imex-update}
\end{equation}
for all $w\in V_h^k$.

For the spatial discretization, we use the upwind numerical flux for the nonlinear flux \(f(u)\) defined in (\ref{eq:upwind-flux}) and alternating numerical fluxes for the dispersive term defined in (\ref{eq:alternating-dispersive-flux}). Under periodic boundary conditions, by choosing the test function $w=u_h$ in \eqref{eq:semidiscrete}, we have the semi-discrete energy balance
\begin{equation} \label{eq:energybalance}
    \frac12\frac{d}{dt}\mathcal E_h(u_h) = \mathcal N_h(u_h,u_h) + \epsilon \mathcal L_h(u_h,u_h).
\end{equation}
For a nonnegative numerical solution $u_h$, the nonlinear operator $\mathcal{N}_h$ with the upwind numerical flux satisfies $\mathcal{N}_h(u_h,u_h) \leq 0$ (see \cite[Section~4]{BonaChenKarakashianXing2013}). With the alternating numerical fluxes, the dispersive term satisfies $\mathcal{L}_h(u_h,u_h) \leq 0$, and contributes nonnegative dissipation to the semi-discrete energy balance; see \cite[Proposition~2.1]{YanShu2002}. As a result from \eqref{eq:energybalance}, the semi-discrete energy $\mathcal E_h(u_h)$ is non-increasing with these numerical fluxes. This semi-discrete energy estimate does not directly lead to energy dissipation for the fully discrete IMEX method, which may require a separate analysis of the time discretization and any associated time-step constraint. 

\subsection{Energy-conserving LDG scheme with second order midpoint rule}\label{sec:EC-LDG}
As an energy-conserving reference scheme, we combine the semi-discrete LDG method with the second order implicit midpoint rule. For the convection operator $\mathcal N_h$, we use the energy-conservative nonlinear flux \eqref{eq:general-entropy-conservative-flux}. For the dispersion operator $\mathcal L_h$, we use the central numerical fluxes defined in \eqref{eq:central-dispersive-flux}. 

Given $u_h^n\in V_h^k$, the midpoint approximation
$m_h\in V_h^k$ satisfies
\begin{equation}
(m_h,w)
=
(u_h^n,w)
+\frac{\Delta t_n}{2}
\left( \mathcal N_h(m_h,w) +\mathcal L_h(m_h,w) \right),
\qquad \forall w\in V_h^k.
\label{eq:nonlinear-midpoint}
\end{equation}
The auxiliary variables entering the operator $\mathcal L_h(m_h)$ are determined by \eqref{eq:ldg-spatial} with $u_h=m_h$ and the central numerical fluxes.
The solution is then updated by
\begin{equation}
u_h^{n+1}=2m_h-u_h^n,
\label{eq:midpoint-update}
\end{equation}
so that $m_h=(u_h^{n+1}+u_h^{n})/2$.

This LDG method was studied in \cite{karakashian2016} and will serve as a reference scheme. 
Under periodic boundary conditions, with these choices of numerical fluxes and exact evaluation of the spatial integrals, we have
\[
\mathcal N_h(v_h,v_h)=0,
\qquad
\mathcal L_h(v_h,v_h)=0,
\qquad \forall v_h\in V_h^k.
\]
Taking the test function $w=m_h$ in \eqref{eq:nonlinear-midpoint} and using \eqref{eq:midpoint-update}, we obtain
\begin{align*}
\mathcal E_h(u_h^{n+1})-\mathcal E_h(u_h^n)
&=(u_h^{n+1}-u_h^n,u_h^{n+1}+u_h^n)
=4(m_h-u_h^n,m_h)\\
&=2\Delta t_n \left( \mathcal N_h(m_h,m_h) +\mathcal L_h(m_h,m_h) \right)
=0.
\end{align*}
Therefore, we have the following proposition on the energy conservation property of the proposed method. 
\begin{proposition}
Using the  energy-conservative numerical flux in $\mathcal N_h$ and central numerical fluxes in $\mathcal L_h$, the method (\ref{eq:nonlinear-midpoint}) and (\ref{eq:midpoint-update}) with periodic boundary conditions preserves the discrete energy:
   \begin{equation}
       \mathcal E_h(u_h^{n+1})=\mathcal E_h(u_h^{n}).
   \end{equation}
\end{proposition}

\section{Optimization-based invariant corrections} 
\label{sec:optimization} 
We develop invariant corrections that can be applied after each IMEX time step when solving the gKdV equation. The purpose is to design and solve an optimization problem to ensure the exact invariant conservation at the discrete level. We consider three combinations of invariants: mass and energy; mass and the Hamiltonian; and mass, energy, and the Hamiltonian. 

We define the invariant constraint sets in Section \ref{constraints}, and present four correction methods: a closed-form mass-energy conservation correction (CF-ME), a DYS method for mass and the Hamiltonian conservation (DYS-MH), a DYS method combining the closed-form mass–energy correction with the Hamiltonian conservation (DYS-ME-H), and an ADMM method for preserving all three constraints (ADMM-MEH).

\subsection{Invariant constraint sets}\label{constraints} 
For any $v_h\in V_h^k$, let $\mathbf{v}_h\in\mathbb{R}^{N(k+1)}$ denote its global DG coefficient vector, with local entries \(v_{j}^{\ell}\),  $j=1, \ldots, N$, $\ell=0,\ldots, k$. 

The elementwise local Hamiltonian with $Q_h^{\mathrm{loc}}$ was defined in Section \ref{sec:notation}. We now define a discrete Hamiltonian using the global derivative reconstruction via the weak LDG derivative matrix $Q_h^{\mathrm{glob}}$. 
Given the numerical flux $\widehat u_h$, from the weak formulation for $q_h$ in \eqref{q_eqn}, we have
\begin{equation}
    M \textbf{q}_h + D^\top_{\mathrm{vol}} U_h -F_{\hat{u}}U_h=0,
\end{equation}
where $\textbf{q}_h$ is the coefficient vector of the LDG auxiliary variable $q_h$, and 
$F_{\hat{u}}$ denotes the boundary matrix associated with the numerical flux $\widehat u_h$. 
Therefore the global LDG derivative matrix is defined by
\begin{equation}
    Q^{\mathrm{glob}}_h:=-D^\top_{\mathrm{vol}} + F_{\hat{u}}, \qquad \textbf{q}_h=M^{-1} Q^{\mathrm{glob}}_h U_h.
\end{equation}
The discrete Hamiltonian $H_h(U_h)$ is then defined by \eqref{discrete_Hamiltonian}, using either $Q_h=Q_h^{\mathrm{loc}}$ or $Q_h=Q_h^{\mathrm{glob}}$.

Let \(u_0(x)=u(x,0)\) denote the continuous initial condition, and let
\(u_h^0=P_hu_0\in V_h^k\) be its \(L^2\) projection onto the DG space. We denote the corresponding global coefficient vector by $\mathbf U^0_h\in\mathbb{R}^{N(k+1)}$. The target invariant values are computed from this discrete initial state:
\[
\mathcal{M}^0=\mathcal{M}(u_h^0),\qquad
\mathcal{E}^0=\mathcal{E}(u_h^0),\qquad
\mathcal{H}^0= H_h(U_h^0).\]
For any $v_h$ $\in V^k_h$, $\mathcal{M}(v_h)$, $\mathcal{E}(v_h)$ and $\mathcal{H}(v_h)$ are calculated by (\ref{discrete-mass}), (\ref{discrete-energy}), and (\ref{discrete_Hamiltonian}), respectively. Here, \(\mathcal{H}^0\) is computed using the same derivative matrix (either \(Q_h^{\mathrm{loc}}\) or \(Q_h^{\mathrm{glob}}\)) as in the Hamiltonian constraint.

\paragraph{Mass constraint}
The coefficient vectors with the prescribed mass form the affine hyperplane
\begin{equation} \label{eq:def:A}
A = \left\{ \textbf{v}_h\in \mathbb{R}^{N(k+1)} \;\middle|\; \mathbf{m}^\top \textbf{v}_h = \mathcal{M}^0 \right\}.    
\end{equation}

\paragraph{Energy constraint} 
The coefficient vectors with the prescribed quadratic energy form the set
\begin{equation} \label{eq:def:BE}
B_E
=
\left\{
\textbf{v}_h\in\mathbb{R}^{N(k+1)}
\;\middle|\;
\textbf{v}_h^\top M\textbf{v}_h=\mathcal{E}^0
\right\}.
\end{equation}

\paragraph{The Hamiltonian constraint} The coefficient vectors with the prescribed Hamiltonian form the set
\begin{equation} \label{eq:def:BH}
B_H
=
\left\{
\textbf{v}_h\in\mathbb{R}^{N(k+1)}
\;\middle|\;
H_h(\textbf{v}_h)=\mathcal{H}^0
\right\}.
\end{equation}

The mass constraint set $A$ is convex, whereas $B_E$ and $B_H$ are generally nonconvex.
By construction, we have that
\[\mathbf U_h^0\in A\cap B_E\cap B_H,\]
so all three combinations of constraints considered here are feasible at the initial condition.

\subsection{Closed-form correction for mass-energy conservation} \label{sec:close-form}
The first optimization problem is to seek for a nearest-point correction to the numerical solution $u_h^n(x)$ (or its global coefficients vector $\mathbf U_h^n$), which satisfy the mass and energy constraints simultaneously:
\begin{equation} \label{eq:optimization:ME}
\hat{\mathbf U}_{h}^n = \operatorname*{arg\,min}_{\mathbf y\in A\cap B_E}
\frac12\|\mathbf y-\mathbf U_h^n\|_M^2
=\operatorname*{arg\,min}_{\mathbf y\in A\cap B_E}
\frac12(\mathbf y-\mathbf U_h^n)^\top M(\mathbf y-\mathbf U_h^n).
\end{equation}
This can also be viewed as the projection onto the mass–energy constraint set $A\cap B_E$.

For any given state $\mathbf{v}$ and a nonempty closed set $C$, we introduce the notation 
\[
P_C^M(\mathbf v) := 
\operatorname*{arg\,min}_{\mathbf y\in C}
\frac12\|\mathbf y-\mathbf v\|_M^2.
\]
In the case when the minimizer is nonunique, this denotes a selected minimizer.

To project \(\mathbf{v}\) onto the mass constraint set \(A\) with respect to the mass-matrix inner product, we solve the optimization problem for $P_{A}^M(\mathbf{v})$. With the definition of the set $A$ in \eqref{eq:def:A}, the projection is uniquely determined. The Lagrange multiplier formulation yields the explicit projection
\begin{equation} \label{proj:mass}
P_A^M(\mathbf{v})=
\mathbf{v}+\frac{\mathcal{M}^0-\mathbf{m}^\top \mathbf{v}}{d}\,M^{-1}\mathbf{m},
\end{equation}
where $d=\mathbf{m}^\top M^{-1}\mathbf{m}$.
Therefore, the mass projection requires only the solution of a linear system involving $M$. 
Since $M^{-1}m$ and $m^\top M^{-1}m$ are independent of $\mathbf{v}$, they can be precomputed, making the repeated computation of the projection computationally inexpensive.

To project \(\mathbf{v}\) onto the energy constraint set \(B_E\) using the mass-matrix inner product, we solve the optimization problem for $P_{B_E}^M(\mathbf{v})$. For \(\mathbf{v}\neq\mathbf{0}\), with the definition of $B_E$ in \eqref{eq:def:BE}, the Lagrange multiplier formulation yields the explicit projection
\begin{equation} \label{proj:energy}
P_{B_E}^M(\mathbf{v})
=
\sqrt{\frac{\mathcal{E}^0}{\mathbf{v}^\top M\mathbf{v}}}\,\mathbf{v}.
\end{equation}
Therefore, this projection is in fact a radial scaling of the state \(\mathbf{v}\), and does not require any iterative solve.

With the closed-form expressions for each of the mass and energy projections, we can now construct the projection to enforce both mass and energy conservation simultaneously. 
Let us first consider the set $A\cap B_E$. For any state $\mathbf v_1 \in A$, we can decompose it as the summation of two components
\begin{equation}
\mathbf v_1=\mathbf c+\mathbf w, \quad
 \text{ where }
\mathbf c=\frac{\mathcal{M}^0}{d}M^{-1}\mathbf{m},
\text{ and }
\mathbf w=\mathbf v_1-\mathbf c,    
\end{equation}
where the $\mathbf c$ component carries the prescribed mass and $\mathbf w$ has zero mass:
\begin{equation*}
\mathbf{m}^\top \mathbf c=\mathcal{M}^0,\qquad \mathbf{m}^T\mathbf w=0.
\end{equation*}
Since $M\mathbf c=({\mathcal{M}^0}/{d})\mathbf{m}$, these components are orthogonal in the following sense:
\[
\mathbf c^\top M \mathbf w = ({\mathcal{M}^0}/{d})\mathbf{m}^\top \mathbf w = 0,
\]
and the energy of $\mathbf v_1$ is given by 
\begin{equation*}
    \|\mathbf v_1\|_M^2 = \mathbf v_1^\top M \mathbf v_1 
    = \mathbf c^\top M \mathbf c + \mathbf w^\top M \mathbf w 
    = \frac{(\mathcal{M}^0)^2}{d} + \|\mathbf w\|_M^2.
\end{equation*}
Therefore, the set $A\cap B_E$ can be defined by:
\begin{equation}
A\cap B_E =
\left\{ \mathbf c+\mathbf z: \quad 
\mathbf c=\frac{\mathcal{M}^0}{d}M^{-1}\mathbf{m}, \,
\mathbf m^\top\mathbf z=0,\,
\|\mathbf z\|_M^2=\mathcal{E}^0-\frac{(\mathcal{M}^0)^2}{d}
\right\}.
\end{equation}

For the state $\mathbf{v}$, to compute the projection 
$P_{A\cap B_E}^M(\mathbf v)$, 
we first correct the mass by setting 
\[
\mathbf v_1=P_A^M(\mathbf v)
=\mathbf v+\frac{\mathcal{M}^0-\mathbf{m}^\top \mathbf v}{d}M^{-1}\mathbf{m},
\]
which satisfies the mass constraint. Then we have 
\begin{equation}
\mathbf w=\mathbf v_1-\mathbf c 
=\mathbf v-\frac{\mathbf{m}^\top \mathbf v}{d}M^{-1}\mathbf{m}.
\end{equation}

For any $\mathbf c+\mathbf z \in A\cap B_E$, following the orthogonality of the mass projection, we have 
\begin{align*}
    &\|\mathbf c+\mathbf z-\mathbf v\|_M^2 
    = \|\mathbf z-\mathbf w+\mathbf v_1-\mathbf v\|_M^2 
    =\|\mathbf z-\mathbf w\|_M^2 + \|\mathbf v_1-\mathbf v\|_M^2.
\end{align*}
Therefore, the minimal distance is achieved by minimizing $\|\mathbf z-\mathbf w\|_M^2$ subject to the constraint  
$\mathbf m^\top\mathbf z=0,\,\|\mathbf z\|_M^2=\mathcal{E}^0-(\mathcal{M}^0)^2/d$, which can be obtained with $\mathbf z=P_{B_E}^M(\mathbf w)$ with a new defined energy of $\|\mathbf z\|_M^2=\mathcal{E}^0-(\mathcal{M}^0)^2/d$. 
Therefore, the closed-form projection onto the mass–energy constraint set $A\cap B_E$ is given by 
\begin{equation}  
P_{A\cap B_E}^M(\mathbf v)
=
\mathbf c
+
\sqrt{\frac{\mathcal{E}^0-(\mathcal{M}^0)^2/d}{\mathbf w^\top M \mathbf w}}\,
\mathbf w.\label{mass-energy-close-f}
\end{equation}

Below we list several comments regarding the closed-form projection \eqref{mass-energy-close-f}. 
First, since $\mathbf m^\top U_h^0=\mathbf m^\top\mathbf c=\mathcal M^0$
and $M\mathbf c=(\mathcal M^0/d)\mathbf m$, we always have
\begin{equation*}
\begin{aligned}
\mathcal E^0-\frac{(\mathcal M^0)^2}{d}
&={\mathbf U_h^0}^\top M \mathbf U_h^0 -\frac{\mathcal{M}^0}{d}\mathbf{m}^\top {\bf c} 
=(\mathbf U_h^0)^\top M \mathbf U_h^0-\mathbf c^\top M\mathbf c\\
&=(\mathbf U_h^0-\mathbf c)^\top M(\mathbf U_h^0-\mathbf c) \ge0,
\end{aligned}
\end{equation*}
where the last equality follows from
\[
\mathbf c^\top M(\mathbf U_h^0-\mathbf c)
=\frac{\mathcal M^0}{d}\mathbf m^\top(\mathbf U_h^0-\mathbf c)=0.
\]
Second, if $\mathcal{E}^0=(\mathcal{M}^0)^2/{d}$ holds, then $\mathbf U_h^0=\mathbf c$ represents the constant initial condition, therefore $\mathbf c$ satisfies both the mass and energy constraints and $P_{A\cap B_E}^M(\mathbf v) = \mathbf c$. Lastly, if $\mathbf w=\mathbf 0$ and $\mathcal{E}^0>{(\mathcal{M}^0)^2}/{d}$ (which means that solution $u_h^n(x)$ is constant while the initial condition is not constant), the solution \eqref{mass-energy-close-f} is not unique. 
For any $\mathbf z\neq\mathbf 0$ satisfying $\mathbf{m}^\top \mathbf z=0$, direct calculation shows that the state
\[
    \mathbf c+
    \sqrt{\frac{\mathcal{E}^0-(\mathcal{M}^0)^2/d}{\mathbf z^\top M\mathbf z}}\,
    \mathbf z
\]
satisfies both the mass and energy constraints. 
For example, we can choose $\mathbf z=\mathbf U_h^0 - \mathbf c$, which is always available.  

\subsection{Optimization procedure for Mass-Hamiltonian correction (DYS-MH)}\label{sec: DYS-MH}
Next, we consider another optimization problem, with the goal to seek for a nearest-point correction to the global coefficients vector $\mathbf U_h^n$ of the numerical solution $u_h^n(x)$, which satisfies mass and the Hamiltonian constraints simultaneously:
\begin{equation} \label{eq:optimization:MH}
P_{A\cap B_H}^M(\mathbf U_h^n) =\operatorname*{arg\,min}_{\mathbf y\in A\cap B_H}
\tfrac12\|\mathbf y-\mathbf U_h^n\|_M^2.
\end{equation}

Unlike the previous optimization problem, we cannot find a closed-form solution to this optimization problem. The solution is constructed using an iteration motivated by DYS algorithm. The mass constraint projection can be computed exactly, while we replace the Hamiltonian projection by the scalar correction defined below. 
In our numerical experiments, the scalar Hamiltonian correction produces solutions in close agreement with those obtained using the full nonlinear projection, while with much reduced computational cost.
Since $B_H$ is nonconvex, the classical DYS convergence theory does not apply directly, and the modified iteration we used to compute a solution is not guaranteed to recover the global minimizer of \eqref{eq:optimization:MH}.

\paragraph{Scalar Hamiltonian correction} For a given coefficient vector \(\mathbf{v}\), the full mass-metric projection onto the Hamiltonian constraint set is defined by
\[
P_{B_H}^{M}(\mathbf{v})
=
\operatorname*{arg\,min}_{\mathbf{y}\in B_H}
\frac12\|\mathbf y-\mathbf v\|_M^2,
\]
which seeks a state on the discrete Hamiltonian constraint manifold that minimizes the mass-matrix distance from \(\mathbf{v}\). 
The Lagrangian associated with this constrained optimization problem is
\[
\mathcal{L}(\mathbf{y},\lambda)
=
\frac12(\mathbf{y}-\mathbf{v})^\top M(\mathbf{y}-\mathbf{v})
+
\lambda\bigl(H_h(\mathbf{y})-\mathcal{H}^0\bigr),
\]
which yields the following nonlinear system
\[
\begin{gathered}
F(\mathbf{y},\lambda)
=
M(\mathbf{y}-\mathbf{v})
+\lambda\nabla H_h(\mathbf{y})
=0,\qquad
c(\mathbf{y})
=
H_h(\mathbf{y})-\mathcal{H}^0
=0.
\end{gathered}
\]
For the cubic discrete Hamiltonian \eqref{discrete_Hamiltonian} with the derivative matrix $Q_h=Q_h^{\mathrm{glob}}$, the Hamiltonian gradient takes the form
\[
[\nabla H_h(\mathbf{y})]_{j,m}
=
\varepsilon[Q_h^\top M^{-1}Q_h\mathbf{y}]_{j,m}
-
\frac{h_j}{2}
\sum_{g=1}^{n_g} w_g
\left(
\sum_{\ell=0}^{k}
y_{j}^{\ell}\widehat{\phi}_{\ell}(\xi_g)
\right)^2
\widehat{\phi}_m(\xi_g),
\]
where $j=1,\ldots,N$ and $m=0,\ldots,k$.

Instead of solving the full nonlinear system for the Hamiltonian projection, we apply a one-dimensional correction in the negative Hamiltonian gradient direction. 
Given \(\mathbf{v}\), the correction direction is defined by
$\mathbf{d} =-M^{-1}\nabla H_h(\mathbf{v})
$. We seek the corrected state in the form $\mathbf{w}(\alpha)=
\mathbf{v}+\alpha\mathbf{d}$,
where \(\alpha\in\mathbb{R}\) is chosen to satisfy the Hamiltonian constraint. Thus, $\alpha$ solves
\begin{equation}\label{newton}
H_h(\mathbf{v}+\alpha\mathbf{d})-\mathcal{H}^0
=0.   
\end{equation}
Once \(\alpha\) is found, the corrected state is $\mathbf{v}+\alpha\mathbf{d}$. This correction enforces the target Hamiltonian up to the tolerance of
the scalar nonlinear solve. The search is
restricted to the affine line $\left\{\mathbf{v}+\alpha\mathbf{d}
:\alpha\in\mathbb{R}
\right\}$. This reduces the Hamiltonian correction from a nonlinear system in all
DG coefficients to a scalar root-finding problem.

We solve (\ref{newton}) using Newton's method. The initial value is
obtained by linearizing the Hamiltonian constraint at \(\mathbf{v}\):
\[
\alpha^{(0)}
=
-\frac{H_h(\mathbf{v})-\mathcal{H}^0}
       {\nabla H_h(\mathbf{v})^\top \mathbf{d}}.
\]
The Newton iteration is given by 
\[
\alpha^{(m+1)}
=
\alpha^{(m)}
-
\frac{
H_h\!\left(\mathbf{v}+\alpha^{(m)}\mathbf{d}\right)-\mathcal{H}^0
}{
\nabla H_h\!\left(
\mathbf{v}+\alpha^{(m)}\mathbf{d}
\right)^\top \mathbf{d}
}.
\]
We denote the tolerance for the Hamiltonian constraint by
$\mathrm{tol}_H$, and accept the state $\mathbf{v}$ if $\left|H_h(\mathbf{v})-\mathcal{H}^0\right| \leq \mathrm{tol}_H$.

If Newton's method does not converge, we expand a search interval until a sign change of (\ref{newton}) is found and then apply Brent's method.

We denote the converged solution of the Newton's method by:
\[\mathcal C_H(\mathbf v):=\mathbf v+\alpha\mathbf d,\]
which enforces the Hamiltonian constraint along a scalar direction. 

\paragraph{DYS algorithm} We now apply the DYS algorithm to the minimization problem \eqref{eq:optimization:MH}, written as minimizing the sum of three functions:
\[
\operatorname*{arg\,min}_{\mathbf y} \; \Phi+\iota_A+\iota_{B_H},
\]
where $\iota_C$ is zero on $C$ and $+\infty$ elsewhere, and
\[\Phi(\mathbf y)=\tfrac12\|\mathbf y-\mathbf U_h^n\|_M^2.\]
The DYS iteration takes the following form: starting from 
$s^0=\mathbf U_h^n$, for any $m \geq 0$,
\begin{align}
v^{m+1} &= P_A^M\bigl( s^m \bigr), \\
\eta &= 2v^{m+1} - s^{m} -\gamma \operatorname{grad}_M\!\Phi (v^{m+1})\\
w^{m+1}&= \mathcal C_H \bigl( \eta \bigr), \\
s^{m+1}& = s^m +w^{m+1} -v^{m+1},
\end{align}
where $\operatorname{grad}_M\!\Phi(v)=M^{-1}\nabla\Phi(v)=v-U_h^n$, and $\gamma>0$ is the splitting step size. 

\paragraph{Stopping criterion}
We specify a tolerance $\mathrm{tol}$
for the DYS algorithm and a maximum number of iterations $K_{\max}$. After each iteration, we check the stopping criterion $\text{residual}:=\|w^{m+1}-v^{m+1}\| <\mathrm{tol}$, or whether the iteration count  reaches $K_{\max}$. If either condition is met, the iteration is terminated and the computed solution $v^{m+1}$ is accepted as the updated DG solution $\mathbf U_h^n$ at time $t^n$. The DG method then advances to the next time step.

\subsection{Optimization procedure for Mass-Energy-Hamiltonian correction (DYS-ME-H)}
Next, we consider a different optimization problem, with the goal to seek for an updated global coefficients vector $\mathbf U_h^n$, which satisfy mass, energy and the Hamiltonian constraints simultaneously:
\begin{equation} \label{eq:optimization:MHE}
P_{A\cap B_E\cap B_H}^M(\mathbf U_h^n) =\operatorname*{arg\,min}_{\mathbf y\in A\cap B_E\cap B_H}
\tfrac12\|\mathbf y-\mathbf U_h^n\|_M^2.
\end{equation}

We extend the proposed DYS-MH algorithm to this problem. The mass projection is then replaced by the projection onto $A\cap B_E$, evaluated using the closed-form formula in (\ref{mass-energy-close-f}). Although this projection has a closed-form expression, the set $A\cap B_E$ is generally nonconvex. 
For the projection onto the other constraint set $B_H$, we continue to use the scalar Hamiltonian correction.

Simultaneously enforcing the mass, energy, and Hamiltonian conservation can make the nonlinear correction more challenging. In our numerical experiments, using the Hamiltonian with $Q_h=Q_h^{\mathrm{glob}}$ led to slower convergence and occasional difficulty reaching the prescribed tolerances. Therefore, we use the elementwise local Hamiltonian with $Q_h=Q_h^{\mathrm{loc}}$ in the DYS-ME-H algorithm. 
Let $\mathcal C_H^{\mathrm{loc}}$ denote the scalar Hamiltonian correction defined in the preceding subsection, where we use $Q_h^{\mathrm{loc}}$ and replace $B_H$ by $B_H^{\mathrm{loc}}
:=\left\{\mathbf x:\ H_h^{\mathrm{loc}}(\mathbf x)
=\mathcal H^{0,\mathrm{loc}}\right\}$. 
We apply the DYS-MH algorithm with $P_A^M$ replaced by $P_{A\cap B_E}^M$ and $\mathcal C_H$ replaced by $\mathcal C_H^{\mathrm{loc}}$. The rest are the same as for DYS-MH. 

\subsection{Consensus ADMM correction for Mass-Energy-Hamiltonian correction (ADMM-MEH)} Lastly, we consider a different approach to enforce the mass, energy, and the Hamiltonian constraints simultaneously, by using the scaled consensus ADMM iteration to solve \eqref{eq:optimization:MHE} numerically. 

Given the coefficient vector $\mathbf U_h^n$, we introduce four auxiliary coefficient vectors $\mathbf u_0,\mathbf u_1,\mathbf u_2,\mathbf u_3$, and a consensus variable \(\mathbf z\), and then write the constrained problem as
\begin{equation}
\begin{aligned}
\min\quad &\Phi(\mathbf u_0)+\iota_A(\mathbf u_1)
+\iota_{B_E}(\mathbf u_2)
+\iota_{B_H^{\mathrm{loc}}}(\mathbf u_3)\\
\text{subject to}\quad
&\mathbf u_i=\mathbf z,\qquad i=0,1,2,3.
\end{aligned}
\end{equation}

\paragraph{Scaled consensus ADMM}
We define the scaled dual variables $\mathbf{d}_0,\mathbf{d}_1,\mathbf{d}_2,\mathbf{d}_3$, and choose a penalty parameter $\rho>0$ (e.g., $\rho=1$). We set the initial value of $\mathbf{z}$ to $\mathbf{z}^0 = \widetilde{\mathbf u}$, and also set $\mathbf{d}_i^0=0$, for $i=0,1,2,3$. The mass and energy step use the exact projections \eqref{proj:mass} and \eqref{proj:energy}. For the Hamiltonian projection, we use the scalar correction $\mathcal C_H^{\mathrm{loc}}$ described in the previous subsections. 

For $m=0,1,\ldots,K_{\max}-1$, we perform the updates:
\begin{equation}\label{eq:admm-updates}
\begin{aligned}
\text{Local updates:}\quad
&\mathbf{u}_0^{m+1}
 = \frac{\mathbf U_h^n
   + \rho(\mathbf{z}^m-\mathbf{d}_0^m)}{1+\rho},\\
&\mathbf{u}_1^{m+1}
 = P_A^M(\mathbf{z}^m-\mathbf{d}_1^m),\\
&\mathbf{u}_2^{m+1}
  = P_{B_E}^M(\mathbf{z}^m-\mathbf{d}_2^m),\\
&\mathbf{u}_3^{m+1}
 = \mathcal C_H^{\mathrm{loc}}(\mathbf{z}^m-\mathbf{d}_3^m),\\
\text{Consensus update:}\quad
&\mathbf{z}^{m+1}
 = \frac14\sum_{i=0}^{3}
   \bigl(\mathbf{u}_i^{m+1}+\mathbf{d}_i^m\bigr),\\
\text{Dual updates:}\quad
&\mathbf{d}_i^{m+1}
 = \mathbf{d}_i^m+\mathbf{u}_i^{m+1}-\mathbf{z}^{m+1},
 \qquad i=0,1,2,3.
\end{aligned}
\end{equation}
Since $B_E$ and $B_H^{\mathrm{loc}}$ are generally nonconvex and the Hamiltonian step is not an exact proximal projection, classical convex ADMM convergence results do not directly apply to this iteration.
\paragraph{Stopping criterion}
We define the primal residual and the change in the consensus variable by
\[
r_{\mathrm{pri}}^{(m+1)}
:=
\sqrt{\sum_{i=0}^{3}
\|\mathbf{u}_i^{m+1}-\mathbf{z}^{m+1}\|^2},
\qquad
r_z^{(m+1)}
:=
\|\mathbf{z}^{m+1}-\mathbf{z}^m\|,
\]
respectively. The dual residual is $r_{\mathrm{dual}}^{(m+1)}:=2\rho\,r_z^{(m+1)}$. The algorithm terminates when
$r_{\mathrm{pri}}^{(m+1)}<\mathrm{tol}$ and $r_z^{(m+1)}<\mathrm{tol}$, or when the maximum number of iterations is reached. The solution $\mathbf{z}^{m+1}$ is accepted as the updated DG solution $u_h^n(x)$ at time $t^n$. Then the DG method proceeds to compute the solution at the next time step.

\subsection{Accuracy of the optimization-based corrections}
At each time step, the DG solution will be corrected by the optimization algorithm \eqref{eq:optimization:ME}, \eqref{eq:optimization:MH} or \eqref{eq:optimization:MHE}. 
The distance objective of these optimization problems aims to find a correction that perturbs the DG solution as little as possible in the $L^2$ norm, while at the same time enforcing the invariant constraints (mass, energy or the Hamiltonian). Similar optimization problems (with constraints based on bound preserving) have been carefully studied in \cite{LiuHuTaitanoZhang2025}, which also commented on the accuracy of such optimization corrections. 
In this subsection, we follow this approach to analyze the accuracy of the optimization-based corrections, although one additional approximation is needed since the $L^2$ projection of the exact solution may not satisfy the invariant constraints. 

Let $\mathcal A_h$ denote one of the sets $A\cap B_E$, $A\cap B_H$, or $A\cap B_E\cap B_H$. Given the vector $\mathbf U_h^n$ (and the associated DG solution $u_h^n(x)$), consider the correction given by 
\begin{equation}
\hat{\mathbf U}_{h}^n = \operatorname*{arg\,min}_{\mathbf y \in \mathcal A_h} \frac12\|\mathbf y - \mathbf U_h^n\|_M^2.
\label{eq:ideal-invariant-correction}
\end{equation}
Let $\hat{u}_h^n(x)$ be the associated piecewise polynomial solution in $V_h^k$. Define the constrained approximation error by
\begin{equation}
\delta_h^n:=\inf_{\mathbf y\in \mathcal A_h}\|y_h-u(\cdot, t^n)\|_{L^2},
\label{eq:constrained-approximation-error}
\end{equation}
where $y_h(x)$ is the DG function associated with the vector $\mathbf y$, and $u(x,t)$ is the exact solution. 
Then for every $\mathbf y \in \mathcal A_h$, the minimizing property and the triangle inequality give
\begin{align*}
\|\hat{u}_{h}^n(x)-u(x,t^n)\|_{L^2}
&\le \|\hat{\mathbf U}_{h}^n-\mathbf U_h^n\|_M +\|u_{h}^n-u(x,t^n)\|_{L^2}\\
&\le \|\mathbf y-\mathbf U_h^n\|_M +\|u_{h}^n-u(x,t^n)\|_{L^2} \\
&\le \|y_h-u(x,t^n)\|_{L^2} + 2\|u_{h}^n-u(x,t^n)\|_{L^2},
\end{align*}
which leads to 
\begin{equation} \label{eq:optimization:accuracy}
    \|\hat{u}_{h}^n(x)-u(x,t^n)\|_{L^2} \le \delta_h^n + 2\|u_{h}^n-u(x,t^n)\|_{L^2}.    
\end{equation}
Therefore, if the pre-correction DG solution $u_h^n(x)$ is of order $O(h^{k+1}+\tau^\nu)$, and the constrained approximation $\delta_h^n$ is of order $O(h^{k+1})$, where $\tau$ is the time step size and $\nu$ is the temporal order, we can conclude that the post-correction DG solution $\hat{u}_h^n(x)$ is of the same order. In other words, the optimization-based corrections don't affect the overall accuracy of the baseline method. 

For the correction \eqref{eq:optimization:ME} to enforce mass and energy conservation, we can establish this approximation property explicitly. Given the exact solution $u(x,t)$, we can compute its $L^2$ projection $P_hu(x,t)\in V_h^k$, which has an approximation error of $O(h^{k+1})$ in $L^2$ norm. Define the constant solution $\bar{u}_0=\mathcal{M}^0/|\Omega|$, which corresponds to the vector $\mathbf c$ in Section \ref{sec:close-form}. 
Following the derivation of the closed-form solution \eqref{mass-energy-close-f}, we can show that the function 
\[w_h(x,t) = \bar{u}_0 + \frac{\sqrt{\mathcal{E}^0-(\mathcal{M}^0)^2/d}}{\| P_hu(x,t) - \bar{u}_0 \|_{L^2}} (P_hu(x,t) - \bar{u}_0)\]
satisfies both the mass and energy constraints. Due to the orthogonal decomposition 
\[u(x,t)-\bar{u}_0 = (u(x,t)-P_hu(x,t))+(P_hu(x,t)-\bar{u}_0),\]
we have 
\[\|P_hu(x,t)-\bar{u}_0\|_{L^2}^2 = \|u(x,t)-\bar{u}_0\|_{L^2}^2 - \|u(x,t)-P_hu(x,t)\|_{L^2}^2.\]
Applying the same idea on the initial condition yields
\[\mathcal{E}^0-(\mathcal{M}^0)^2/d = \|u(x,0)-\bar{u}_0\|_{L^2}^2 - \|u(x,0)-P_hu(x,0)\|_{L^2}^2.\]

Conservation of the mass and energy of the exact solution gives $\|u(x,t)-\bar{u}_0\|_{L^2}^2 = \|u(x,0)-\bar{u}_0\|_{L^2}^2$,
therefore, following the optimal projection error, we have 
\begin{align*}
    &\|P_hu(x,t)-\bar{u}_0\|_{L^2}^2 - (\mathcal{E}^0-(\mathcal{M}^0)^2/d) \\
    & \qquad
    = \|u(x,0)-P_hu(x,0)\|_{L^2}^2 - \|u(x,t)-P_hu(x,t)\|_{L^2}^2
    = O(h^{2k+2}).
\end{align*}
Hence, we can conclude that
\begin{align*}
    \delta_h^n 
    &\le \|w_h(x,t^n)-u(x,t^n)\|_{L^2} \le  \|w_h(x,t^n)-Pu(x,t^n)\|_{L^2} + O(h^{k+1})\\
    & = \left| \|P_hu(x,t)-\bar{u}_0\|_{L^2} - \sqrt{\mathcal{E}^0-(\mathcal{M}^0)^2/d} \right| + O(h^{k+1}) = O(h^{k+1}),
\end{align*}
and the accuracy of the close-form correction follows from Equation \eqref{eq:optimization:accuracy} and the discussion that follows. In the DYS-MH and DYS-ME-H algorithms, we used a scalar Hamiltonian correction instead of the full space Hamiltonian correction, and we cannot establish the optimal $O(h^{k+1})$ rate of $\delta_h^n$ as in the closed-form case. 

\subsection{Algorithms} 
Algorithms~\ref{alg:ldg-two-blocks} summarizes the IMEX-LDG method with the optimization-based invariant correction using either DYS or ADMM. At each step of the IMEX temporal discretization, a provisional DG solution is first computed, and the optimization-based correction is then applied. 
The final corrected iterate is taken as the updated numerical solution.
For CF-ME, the iterative correction is replaced by a single evaluation of the explicit mass-energy projection. 

\begin{algorithm}
\caption{Invariant-corrected LDG method with DYS or ADMM}
\label{alg:ldg-two-blocks}
\begin{algorithmic}[1]
\Require Initial DG solution $u_h^0$ and a choice of DYS or ADMM for the run
\For{$n=0,\ldots,N_T-1$}
    \State Advance $u_h^n$ by one LDG time step to obtain $\widetilde u_h^{n+1}$.
    \State Apply the chosen correction for at most $K_{\max}$ iterations.
    \Statex
    \begin{minipage}[t]{0.45\linewidth}
        \raggedright
        \textbf{DYS correction}\par
        Set $s^{(0)}=\widetilde u_h^{n+1}$.\par
        Update $v,w,s$ by DYS.\par
        Stop when $\lVert w^{(m+1)}-v^{(m+1)}\rVert<\mathrm{tol}$.\par
        Return $v^{(m+1)}$.
    \end{minipage}\hfill
    \begin{minipage}[t]{0.52\linewidth}
        \raggedright
        \textbf{ADMM correction}\par
        Initialize ADMM from $\widetilde u_h^{n+1}$.\par
        Update $\mathbf u_i,\mathbf z,\mathbf d_i$ by ADMM.\par
        Stop when $r_{\mathrm{pri}}^{(m+1)}<\mathrm{tol}$ and
        $r_z^{(m+1)}<\mathrm{tol}$.\par
        Return the consensus iterate $\mathbf z^{(m+1)}$.
    \end{minipage}
    \State Use the returned iterate to define the corrected DG solution $u_h^{n+1}$.
\EndFor
\end{algorithmic}
\end{algorithm}

\section{Numerical tests}\label{sec: tests}
We investigate the accuracy, convergence, invariant preservation, and computational efficiency of the proposed methods for the gKdV equation
\begin{equation}
    u_t+uu_x + \epsilon u_{xxx}=0,
\end{equation}
on the computational domain $[0,1]$, with $\epsilon={1}/{24^2}$. 
We consider the well-known \textit{cnoidal-wave} solution
\begin{equation}
    u(x,t) = a\,\operatorname{cn}^2\bigl(4K(m)(x - vt - x_0)\bigr),
\end{equation}
where $\operatorname{cn}(z) = \operatorname{cn}(z:m)$ is the Jacobi elliptic function with modulus $m \in (0,1)$, and $K=K(m)$ is the complete elliptic integral of the first kind. 
Here we take $x_0=0$, $a = 192\, m\,\varepsilon\,K(m)^2$, and $v = 64\,\varepsilon\, (2m-1)K(m)^2$. In our tests, we take  $m = 0.9$, which leads to $K(m) \approx 2.57809$ and that the solution $u$ has spatial period $1/2$. 

\subsection{Numerical setup}\label{numerical-setup}
We use the third-order IMEX method combined with the LDG method as the base method, and apply optimization-based invariant corrections. To identify the spatial and temporal discretizations concisely, we use the following notations. U denotes the upwind nonlinear flux, EC the energy-conservative nonlinear flux, C the conservative central dispersive flux, and A the alternating non-conservative dispersive flux. For example, $\mathrm{IMEX\text{-}(U,A)}$ denotes the third-order IMEX method with the upwind nonlinear flux and alternating dispersive flux. 

As a reference of energy conserving method, we also include a second-order implicit midpoint method, denoted by \(\mathrm{MP\text{-}(EC,C)}\). This method uses the energy-conservative nonlinear flux and central dispersive flux. At each time step, we solve the nonlinear midpoint equation using Picard iterations. The quadratic-energy conservation property of this method was established in Section \ref{sec:EC-LDG}.

We use $T$ to denote the final time, $\Delta t$ the time-step size, and $k$ the polynomial degree. Unless otherwise stated, DYS uses
$\gamma=10^{-7}$, stopping tolerance $\mathrm{tol}=10^{-7}$, and at most 50 iterations. The Hamiltonian projection tolerance is set to $\mathrm{tol}_{H}=10^{-9}$. Newton’s method for the Hamiltonian correction is allowed at most $20$ iterations. ADMM uses a stopping tolerance of $10^{-7}$, $\rho=1$, and at most $100$ iterations. 

\subsection{Convergence, accuracy, and computational efficiency}
We first examine spatial convergence and computational cost of the proposed methods for the periodic \textit{cnoidal-wave} solution.
We use uniform meshes with \(N=20,40,80,160,\) and \(320\) cells, and set \(T=10\).
We take \(k=2\), for which third-order spatial accuracy is expected. 
To balance temporal and spatial errors, we take \(\Delta t=0.1h\) for the third-order IMEX-based methods and \(\Delta t=0.1h^{3/2}\) for \(\mathrm{MP\text{-}(EC,C)}\).

\begin{table}[htbp]
\centering
\caption{Convergence, accuracy, and computational cost for the \textit{cnoidal-wave} problem with \(k=2\) with the MP-(EC,C) and IMEX-(U,A) schemes. The errors are reported at $T=10$, with the observed $L^2$ and $L^\infty$ convergence rates shown in parentheses.} 
\label{tab:cnoidal-convergence-accuracy-cost-UA-quadrature}
\resizebox{0.85\textwidth}{!}{%
\setlength{\tabcolsep}{3pt}
\begin{tabular}{c@{\hspace{4pt}}l|ccccc}
\toprule
$N$ & Quantity
& MP-(EC,C)
& IMEX
& CF-ME
& DYS-MH
& DYS-ME-H
\\
\midrule

20
& $L^2$
& 5.41E-02
& 4.64E-01
& 7.96E-03
& 1.50E-02
& 7.98E-03
\\
& $L^\infty$
& 1.03E-01
& 7.83E-01
& 1.65E-02
& 2.87E-02
& 1.66E-02
 \\
& CPU (s)
& 4.00
& 0.70
& 0.78
& 4.18
& 3.35
\\

\midrule
\addlinespace[2pt]

40
& $L^2$
& 4.06E-04 (7.06)
& 2.38E-02 (4.29)
& 3.03E-04 (4.71)
& 5.59E-04 (4.75)
& 3.03E-04 (4.72)
\\

& $L^\infty$
& 1.45E-03 (6.15)
& 4.06E-02 (4.27)
& 1.43E-03 (3.53)
& 1.58E-03 (4.18)
& 1.43E-03 (3.54)
\\
& CPU (s)
& 12.94
& 1.58
& 1.68
& 5.48
& 3.95
\\

\midrule
\addlinespace[2pt]

80
& $L^2$
& 2.57E-05 (3.98)
& 1.48E-03 (4.01)
& 3.74E-05 (3.02)
& 4.32E-05 (3.70)
& 3.74E-05 (3.02)
\\
& $L^\infty$
& 1.13E-04 (3.68)
& 2.61E-03 (3.96 )
& 2.04E-04 (2.81)
& 1.38E-04 (3.52)
& 2.04E-04 (2.81)
\\
& CPU (s)
& 44.89
& 3.73
& 3.97
& 5.77
& 6.36
\\

\midrule
\addlinespace[2pt]

160
& $L^2$
& 3.34E-06 (2.95)
& 1.36E-04 (3.44)
& 4.68E-06 (3.00)
& 4.93E-06 (3.13)
& 4.68E-06 (3.00)
\\
& $L^\infty$
& 1.45E-05 (2.96)
& 2.43E-04 (3.43)
& 2.58E-05 (2.98)
& 1.58E-05 (3.13)
& 2.58E-05 (2.98)
\\
& CPU (s)
& 176.43
& 10.01
& 10.57
& 14.45
& 12.36
\\

\midrule
\addlinespace[2pt]

320
& $L^2$
& 4.17E-07 (3.00)
& 1.55E-05 (3.13)
& 5.85E-07 (3.00)
& 6.72E-07 (2.88)
& 5.85E-07 (3.00)
\\
& $L^\infty$
& 1.66E-06 (3.13)
& 2.78E-05 (3.13)
& 3.22E-06 (3.00)
& 2.18E-06 (2.86)
& 3.22E-06 (3.00)
\\
& CPU (s)
& 766.81
& 30.32
& 31.73
& 42.90
& 34.50
\\

\bottomrule
\end{tabular}
}
\end{table}

We use IMEX-(U,A) as the base method, and apply four different optimization-based invariant corrections. 
Table \ref{tab:cnoidal-convergence-accuracy-cost-UA-quadrature} reports the $L^2$ and $L^\infty$ errors and convergence rates at $T=10$ and the CPU times. 
The results by ADMM-MEH is similar to that of DYS-ME-H and is not included. The observed $L^2$ and $L^\infty$ convergence rates are shown in parentheses. As the mesh is refined, all these methods approach the expected the third-order convergence rate. 
CF-ME, DYS-MH, and DYS-ME-H all reduce the error by approximately one to two orders of magnitude relative to the uncorrected IMEX-(U,A) baseline. CF-ME is the most computationally efficient of the three, with an overhead of approximately \(5\%\) to the baseline CPU time. 
MP-(EC,C) with a smaller time step produces errors comparable to those of the correction methods, but it becomes computationally expensive on the finer meshes.

\begin{figure}[htbp]
    \centering
\includegraphics[width=\textwidth]{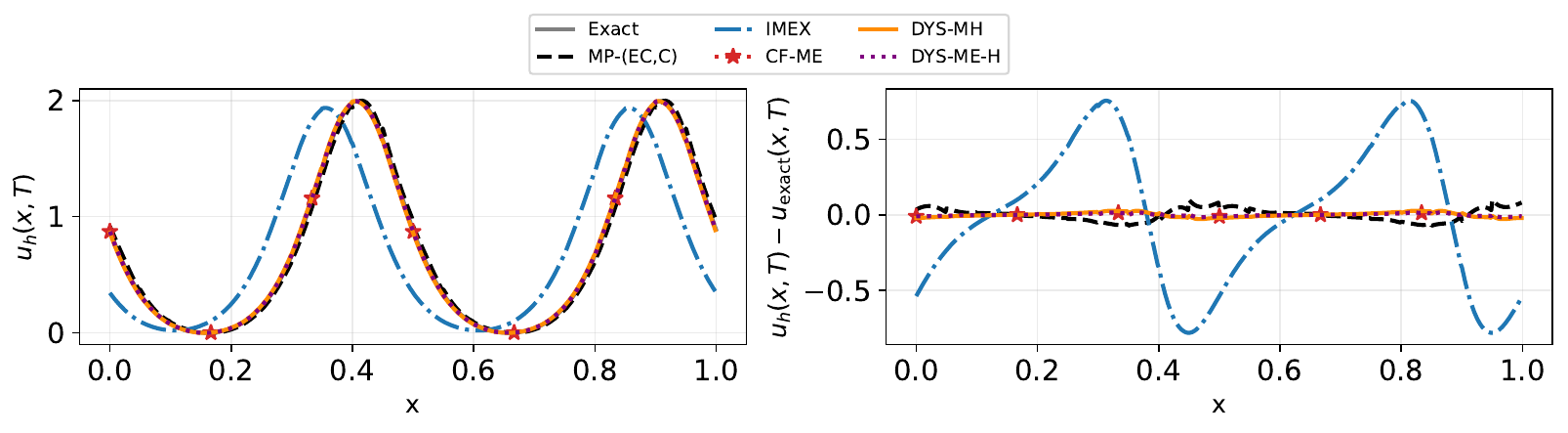}
\caption{Numerical solutions and pointwise errors at \(T=10\) with \(N=20\) for the \textit{cnoidal-wave} problem using the \(\mathrm{IMEX\text{-}(U,A)}\) baseline scheme. 
}
\label{fig:solution-error-comparison}
\end{figure}

Figure \ref{fig:solution-error-comparison} compares the numerical solutions and pointwise errors for \(N=20\) at \(T=10\) using IMEX-(U,A). CF-ME, DYS-ME and DYS-ME-H are more accurate than the uncorrected IMEX-(U,A) method and they also outperform the MP-(EN,C).

\subsubsection{Performance across polynomial degrees and numerical fluxes}
We compare CF-ME, DYS-MH, and DYS-ME-H for
$k=1$, $2$, $3$, and use the IMEX-(U,C) and IMEX-(U,A) baselines with different dispersive fluxes. 
We set $\Delta t = 0.1\min\{h^{(k+1)/3},h\}$, $\mathrm{tol}=10^{-10}$, $\mathrm{tol}_H=10^{-12}$. DYS uses at most $100$ iterations.

Table~\ref{tab:shorttime-polynomial-degree-study-upwind-alternating} reports
the errors for the IMEX-(U,A) baseline schemes with $k=1,2$ and $3$ on meshes $N=40,80,160$, and $320$ at $t=0.1$. Across all methods, we observe a clean second order for $k=1$, third order for $k=2$ and fourth order for $k=3$. 
Table \ref{tab:short-time-polynomial-degree-study-upwind-central} reports the corresponding results for the IMEX-(U,C) baseline schemes. A clean third order of convergence rate for $k=2$. For $k=3$, the observed rates are approximately third order, which aligns with our expectation when the conservative numerical fluxes are used \cite{BonaChenKarakashianXing2013}. 
For $k=1$, the $L^2$ errors decrease under mesh refinement, while we do not observe a clear rate of convergence until $N=1280$. 
These results show that the observed convergence behavior depends on the baseline dispersive numerical flux.

\begin{table}[htbp]
\small
\centering
\setlength{\tabcolsep}{3pt}
\caption{Polynomial-degree study for the 
\(\mathrm{IMEX\text{-}(U,A)}\) baseline. Each entry reports the $L^2$ error at $t=0.1$, with the observed convergence rate shown in parentheses.}
\label{tab:shorttime-polynomial-degree-study-upwind-alternating}
\resizebox{0.65\textwidth}{!}{%
\begin{tabular}{cc|cccccc}
\toprule
Method
& $k$
& $N=40$
& $N=80$
& $N=160$
& $N=320$ 
\\
\midrule

\multirow{4}{*}{Uncorrected}

& 1
& 7.77E-03
& 1.69E-03 $(2.20)$
& 4.03E-04 $(2.07)$
& 9.94E-05 $(2.02)$ \\

& 2
& 2.96E-04
& 3.74E-05 $(2.98)$
& 4.69E-06 $(2.99)$
& 5.87E-07 $(3.00)$ \\

& 3
& 1.38E-05
& 8.70E-07 $(3.98)$
& 5.45E-08 $(4.00)$
& 3.41E-09 $(4.00)$ \\

\midrule

\multirow{4}{*}{CF-ME}
& 1
& 7.56E-03
& 1.68E-03 $(2.17)$
& 4.02E-04 $(2.06)$
& 9.94E-05 $(2.02)$ \\

& 2
& 2.96E-04
& 3.74E-05 $(2.98)$
& 4.69E-06 $(2.99)$
& 5.87E-07 $(3.00)$ 
\\

& 3
& 1.38E-05
& 8.70E-07 $(3.98)$
& 5.45E-08 $(4.00)$
& 3.41E-09 $(4.00)$ 
\\

\midrule

\multirow{4}{*}{DYS-MH}
& 1
& 7.38E-03
& 1.62E-03 $(2.18)$
& 3.89E-04 $(2.06)$
& 9.63E-05 $(2.01)$ 
\\

& 2
& 2.96E-04
& 3.74E-05 $(2.98)$
& 4.69E-06 $(2.99)$
& 5.87E-07 $(3.00)$ 
\\

& 3
& 1.38E-05
& 8.70E-07 $(3.98)$
& 5.45E-08 $(4.00)$
& 3.41E-09 $(4.00)$ 
\\

\midrule

\multirow{4}{*}{DYS-ME-H}

& 1
& 7.53E-03
& 1.68E-03 $(2.17)$
& 4.02E-04 $(2.06)$
& 9.93E-05 $(2.02)$ 
\\

& 2
& 2.96E-04
& 3.74E-05 $(2.98)$
& 4.69E-06 $(2.99)$
& 5.87E-07 $(3.00)$ 
\\

& 3
& 1.38E-05
& 8.70E-07 $(3.98)$
& 5.45E-08 $(4.00)$
& 3.41E-09 $(4.00)$ 
\\
\bottomrule
\end{tabular}
}
\end{table}

\begin{table}[htbp]
\centering
\setlength{\tabcolsep}{3pt}
\caption{Polynomial-degree study for the
\(\mathrm{IMEX\text{-}(U,C)}\) baseline. Each entry reports the $L^2$ error at $t=0.1$, with the observed convergence rate shown in parentheses.}
\label{tab:short-time-polynomial-degree-study-upwind-central}
\resizebox{0.95\textwidth}{!}{%
\begin{tabular}{cc|cccccc}
\toprule

Method
& $k$
& $N=40$
& $N=80$
& $N=160$
& $N=320$ 
& $N=640$
& $N=1280$
\\
\midrule

\multirow{4}{*}{Uncorrected}

& 1
& 2.58E-02
& 7.10E-03 $(1.86)$
& 1.87E-03 $(1.93)$
& 6.95E-04 $(1.43)$ 
& 2.49E-04 $(1.48)$
& 7.63E-05 $(1.71)$\\

& 2
& 2.12E-04
& 2.49E-05 $(3.09)$
& 3.07E-06 $(3.02)$
& 3.83E-07 $(3.00)$ 
& 4.79E-08 $(3.00)$ 
& 5.99E-09 $(3.00)$\\

& 3
& 2.70E-05
& 3.58E-06 $(2.92)$
& 4.71E-07 $(2.93)$
& 5.07E-08 $(3.22)$ 
& 5.47E-09 $(3.21)$ 
& 7.16E-10 $(2.93)$\\

\midrule

\multirow{4}{*}{CF-ME}

& 1
& 2.60E-02
& 7.10E-03 $(1.87)$
& 1.87E-03 $(1.92)$
& 6.98E-04 $(1.42)$ 
& 2.50E-04 $(1.48)$
& 7.64E-05 $(1.71)$
\\

& 2
& 2.12E-04
& 2.48E-05 $(3.09)$
& 3.07E-06 $(3.02)$
& 3.83E-07 $(3.00)$ 
& 4.79E-08 $(3.00)$ 
& 5.99e-09 $(3.00)$\\

& 3
& 2.70E-05
& 3.58E-06 $(2.92)$
& 4.71E-07 $(2.93)$
& 5.07E-08 $(3.22)$ 
& 5.47E-09 $(3.21)$ 
& 7.16E-10 $(2.93)$\\

\midrule

\multirow{4}{*}{DYS-MH}

& 1
& 2.57E-02
& 7.04E-03 $(1.87)$
& 1.86E-03 $(1.92)$
& 6.96E-04 $(1.42)$ 
& 2.49E-04 $(1.48)$ 
& 7.63E-05 $(1.71)$ \\

& 2
& 2.12E-04
& 2.48E-05 $(3.09)$
& 3.07E-06 $(3.02)$
& 3.83E-07 $(3.00)$ 
& 4.79E-08 $(3.00)$ 
& 5.99E-08 $(3.00)$\\

& 3
& 2.70E-05
& 3.58E-06 $(2.92)$
& 4.71E-07 $(2.93)$
& 5.07E-08 $(3.21)$ 
& 5.47E-09 $(3.32)$
& 7.16E-10 $(2.93)$\\

\midrule

\multirow{4}{*}{DYS-ME-H}

& 1
& 2.45E-02
& 6.41E-03 $(1.94)$
& 1.75E-03 $(1.87)$
& 6.86E-04 $(1.35)$ 
& 2.48E-04 $(1.47)$ 
& 7.65E-05 $(1.70)$\\

& 2
& 2.11E-04
& 2.48E-05 $(3.09)$
& 3.07E-06 $(3.02)$
& 3.83E-07 $(3.00)$ 
& 4.79E-08 $(3.00)$ 
& 5.99E-09 $(3.00)$\\

& 3
& 3.51E-05 
& 5.96E-06 $(2.56)$
& 6.42E-07 $(3.21)$
& 5.13E-08 $(3.65)$ 
& 5.35E-09 $(3.26)$ 
& 7.37E-10 $(2.86)$\\

\bottomrule
\end{tabular}%
}
\end{table}

Table \ref{tab:polynomial-degree-study-T10} presents the $L^2$ errors for baseline and corrected IMEX-(U,A) and IMEX-(U,C) for a longer time $T=10$ and $N=40,80,160$ and $320$. 
All the optimization-based corrections consistently improve accuracy over their respective uncorrected baselines and reduce the errors by one to two orders of magnitude.

\begin{table}[htbp]
\centering
\setlength{\tabcolsep}{3pt}
\caption{$L^2$ errors at $T=10$ for
$k=1,2,3$ using IMEX-(U,A),
IMEX-(U,C) baselines.}
\label{tab:polynomial-degree-study-T10}

\resizebox{0.85\textwidth}{!}{%
\begin{tabular}{lc|cccc|cccc}
\toprule
& & \multicolumn{4}{c|}{$\mathrm{IMEX\text{-}(U,A)}$}
  & \multicolumn{4}{c}{$\mathrm{IMEX\text{-}(U,C)}$} \\
\cmidrule(lr){3-6}\cmidrule(lr){7-10}
Method & $k$
& $N=40$ & $N=80$ & $N=160$ & $N=320$
& $N=40$ & $N=80$ & $N=160$ & $N=320$ \\
\midrule

\multirow{3}{*}{Uncorrected}
& 1
& 1.17E+00 & 4.49E-01 & 6.18E-02 & 7.81E-03
& 3.20E-01 & 1.08E+00 & 3.76E-01 & 8.66E-02 \\
& 2
& 2.38E-02 & 1.48E-03 & 1.36E-04 & 1.55E-05
& 1.73E-02 & 1.21E-03 & 1.28E-04 & 1.52E-05 \\
& 3
& 2.53E-04 & 1.25E-05 & 7.57E-07 & 4.70E-08
& 3.33E-04 & 1.63E-05 & 9.72E-07 & 7.07E-08 \\
\midrule

\multirow{3}{*}{CF-ME}
& 1
& 3.95E-02 & 2.97E-03 & 4.27E-04 & 9.95E-05
& 8.63E-02 & 5.96E-02 & 2.37E-02 & 8.91E-03 \\
& 2
& 3.03E-04 & 3.74E-05 & 4.68E-06 & 5.85E-07
& 5.52E-04 & 2.72E-05 & 3.07E-06 & 3.80E-07 \\
& 3
& 1.37E-05 & 8.69E-07 & 5.45E-08 & 3.41E-09
& 2.78E-05 & 3.58E-06 & 4.71E-07 & 5.07E-08 \\
\midrule

\multirow{3}{*}{DYS-MH}
& 1
& 1.47E-01 & 3.03E-02 & 7.15E-03 & 1.76E-03
& 9.69E-02 & 5.84E-02 & 2.33E-02 & 8.88E-03 \\
& 2
& 5.59E-04 & 4.30E-05 & 4.83E-06 & 5.89E-07
& 5.04E-04 & 2.69E-05 & 3.07E-06 & 3.80E-07 \\
& 3
& 1.42E-05 & 8.70E-07 & 5.45E-08 & 3.41E-09
& 2.84E-05 & 3.58E-06 & 4.71E-07 & 5.07E-08 \\
\midrule

\multirow{3}{*}{DYS-ME-H}
& 1
& 3.88E-02 & 2.96E-03 & 4.27E-04 & 9.95E-05
& 6.27E-02 & 4.63E-02 & 2.19E-02 & 9.04E-03 \\
& 2
& 3.03E-04 & 3.74E-05 & 4.68E-06 & 5.85E-07
& 5.52E-04 & 2.72E-05 & 3.07E-06 & 3.80E-07 \\
& 3
& 1.37E-05 & 8.69E-07 & 5.45E-08 & 3.41E-09
& 3.51E-05 & 6.01E-06 & 6.43E-07 & 5.13E-08 \\
\bottomrule
\end{tabular}%
}
\end{table}

\begin{figure}[htbp]
    \centering
    \subfloat{\includegraphics[width=0.4\linewidth]{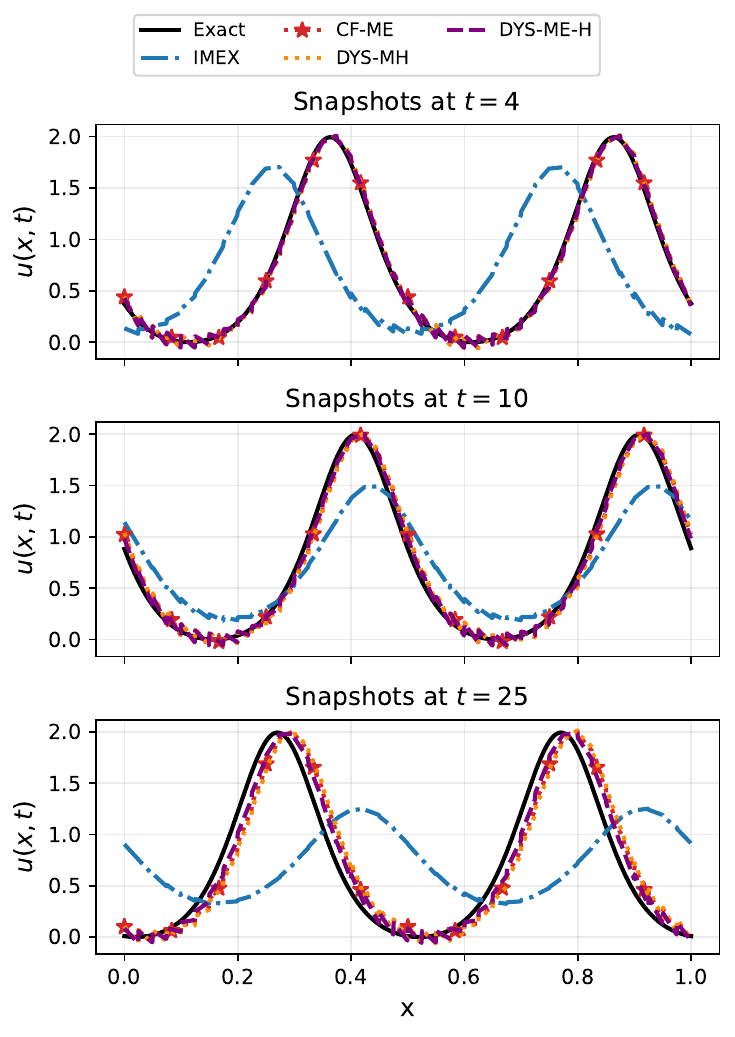}}
    \hspace{1cm}
    \subfloat{
        \includegraphics[width=0.4\linewidth]{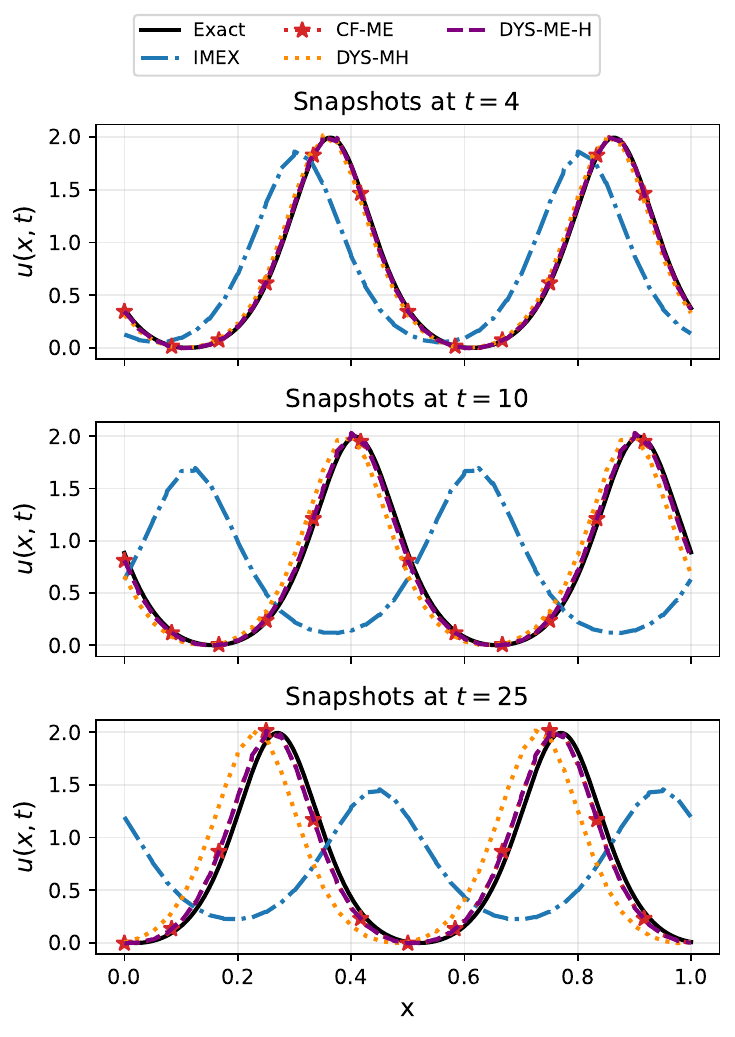}}
    \caption{Snapshots for the \textit{cnoidal-wave} problem with
    \(k=1\), \(N=40\) at \(t=4\), \(10\), \(25\). Left: IMEX-(U,C) baseline; right: IMEX-(U,A) baseline. }
    \label{fig:solution-snapshots-q1-n40-comparison}
\end{figure}

\begin{figure}[htbp]
    \centering
    \subfloat{\includegraphics[width=0.38\linewidth]{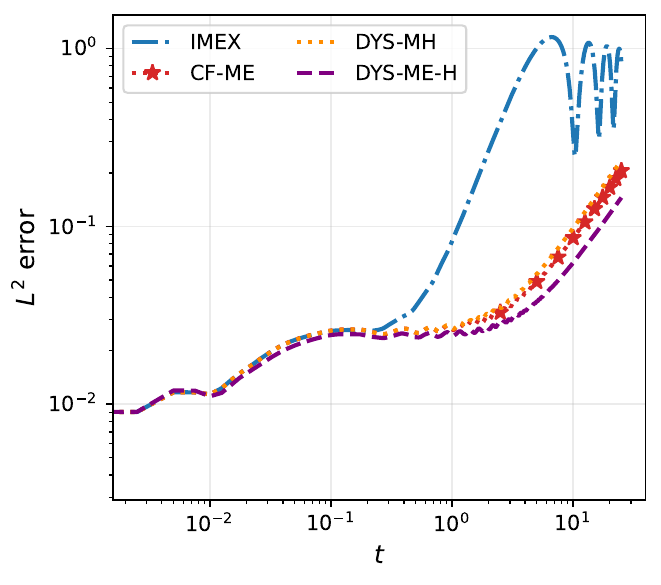}}   
    \hspace{1cm}
    \subfloat{\includegraphics[width=0.38\linewidth]{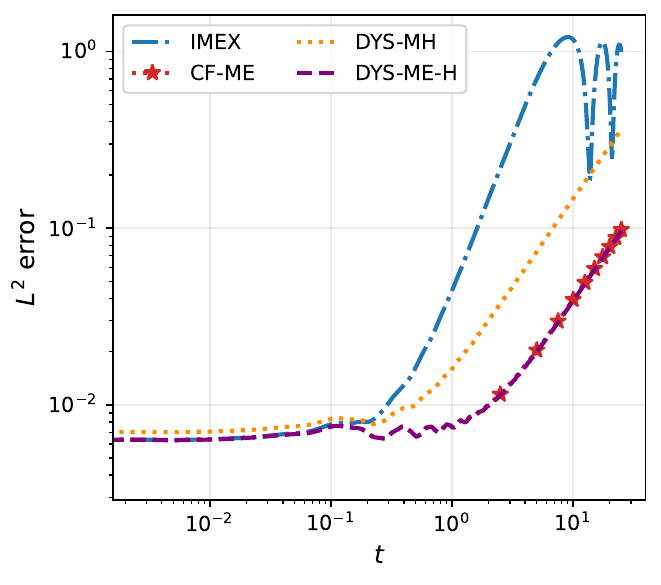}}
    \caption{The $L^2$ error over time for the \textit{cnoidal-wave} problem with
    \(k=1\) and \(N=40\). Left: IMEX-(U,C) baseline; right: IMEX-(U,A) baseline. }
    \label{fig:l2-error-q1-n40-comparison}
\end{figure}

To illustrate the long-time behavior of the corrected solutions, Figure \ref{fig:solution-snapshots-q1-n40-comparison} shows solution snapshots at \(t=4,10,\) and \(25\) for the IMEX-(U,C) and IMEX-(U,A) baselines when $k=1$ and $N=40$, respectively. The uncorrected IMEX solutions exhibit stronger amplitude damping at longer times. The corrected solutions obtained with CF-ME, DYS-MH, and DYS-ME-H remain closer to the exact traveling wave solution, including at the longer time \(t=25\). For IMEX-(U,A) baseline, CF-ME and DYS-ME-H exhibit better agreement with the exact profile than DYS-MH for longer times. 
The time history of the error in $L^2$ norm of these methods are shown in Figure \ref{fig:l2-error-q1-n40-comparison}. We can observe that the corrected methods generally produce much smaller errors than the baseline method, which demonstrate the effectiveness of the optimization-based correction. The oscillation of error of the baseline uncorrected IMEX method is due to the periodic boundary condition. When the error first reach the $O(1)$ maximum, this means the numerical solution is farthest from the exact solution, while it moves closer to the exact solution as an effect of the periodic boundary. 

\subsubsection{ADMM-MEH}
We compare ADMM-MEH and DYS-ME-H using the IMEX-(U,A) baseline. Here, $k=2$, $T=10$, and $\Delta t=0.1h$. Both methods conserve mass, energy, and Hamiltonian within the prescribed tolerance and exhibits third-order $L^2$ and $L^\infty$ convergence rates. Table~\ref{tab:admm_meh_r2} shows that ADMM-MEH yields comparable errors, but requires more computational time than DYS-ME-H. Therefore, we focus on DYS-ME-H in the remainder of this study.

\begin{table}[htbp]
\centering
\caption{Comparison of ADMM-MEH and DYS-ME-H for $k=2$ at $T=10$.}
\label{tab:admm_meh_r2}
\setlength{\tabcolsep}{3pt}
\resizebox{0.7\textwidth}{!}{%
\begin{tabular}{c c c c c c c c c}
\hline
& \multicolumn{5}{c}{ADMM-MEH}
& \multicolumn{3}{c}{DYS-ME-H} \\
\cline{2-6} \cline{7-9}
$N$
& $L^2$ error & Rate
& $L^\infty$ error & Rate & CPU (s)
& $L^2$ error & $L^\infty$ error & CPU (s) \\
\hline
20  & 7.98E-03 & --   & 1.66E-02 & --   & 9.63
    & 7.98E-03 & 1.66E-02 & 3.35 \\
40  & 3.03E-04 & 4.72 & 1.43E-03 & 3.54 & 9.06
    & 3.03E-04 & 1.43E-03 & 3.95 \\
80  & 3.74E-05 & 3.02 & 2.04E-04 & 2.81 & 11.92
    & 3.74E-05 & 2.04E-04 & 6.36 \\
160 & 4.68E-06 & 3.00 & 2.58E-05 & 2.98 & 12.80
    & 4.68E-06 & 2.58E-05 & 12.36 \\
320 & 5.85E-07 & 3.00 & 3.22E-06 & 3.00 & 37.85
    & 5.85E-07 & 3.22E-06 & 34.50 \\
\hline
\end{tabular}
}
\end{table}

\subsubsection{Iteration counts}
We examine the outer iteration counts of the optimization algorithms, including the number of iterations required for convergence. Table~\ref{tab:optimization-iteration-statistics-UC-UA} reports the iteration counts for DYS-MH and DYS-ME-H used with the IMEX-(U,C) and IMEX-(U,A) baselines. 
For both correction methods, the average number of iterations per time step generally decreases as the mesh is refined. The scalar Newton solver used in the Hamiltonian correction typically converges in one or two iterations. On coarser meshes $N=20, 40$, DYS-ME-H requires fewer iterations than DYS-MH. On fine meshes, both optimization converge in several iterations. 

\begin{table}[htbp]
\centering
\setlength{\tabcolsep}{4pt}
\caption{Iteration statistics for DYS-MH and DYS-ME-H with IMEX-(U,C) and IMEX-(U,A).
Average outer iteration counts are reported per time step,
and average Newton iteration counts are reported per call.}
\label{tab:optimization-iteration-statistics-UC-UA}

\resizebox{0.9\textwidth}{!}{%
\begin{tabular}{lrr|ccc|ccc}
\toprule
& & &
\multicolumn{3}{c}{IMEX-(U,C)} &
\multicolumn{3}{c}{IMEX-(U,A)} \\
\cmidrule(lr){4-6}
\cmidrule(lr){7-9}
Method & $N$ & Time steps
& Avg./step & Range & Avg. Newton/call
& Avg./step & Range & Avg. Newton/call \\
\midrule

DYS-MH
& 20  & 2000
& 23.00 & 23    & 1.00
& 23.00 & 23--32 & 1.00 \\

& 40  & 4000
& 9.00  & 9--14 & 1.00
& 9.00  & 9--23 & 1.00 \\

& 80  & 8000
& 2.00  & 1--4  & 1.00
& 2.00  & 1--14 & 1.00 \\

& 160 & 16000
& 1.08  & 1--3  & 1.00
& 1.08  & 1--4  & 1.00 \\

\midrule

DYS-ME-H
& 20  & 2000
& 17.00 & 17 & 1.31
& 12.18 & 9--14    & 1.17 \\

& 40  & 4000
& 7.00 & 7    & 1.23
& 5.00  & 5--7 & 1.09 \\

& 80  & 8000
& 4.00 & 4   & 1.15
& 2.00  & 2--3 & 1.06 \\

& 160 & 16000
& 2.00 & 2    & 1.11
& 1.00 & 1--2 & 1.05 \\

\bottomrule
\end{tabular}%
}
\end{table}

\subsection{Invariant preservation and long-time accuracy}
We examine preservation of mass, energy and Hamiltonian using optimization approach. We set \(k=2\), $T=10$, \(\Delta t=0.1h\) for the IMEX-based methods and \(\Delta t=0.1h^{3/2}\) for MP-(EN,C). We set \(\mathrm{tol}=10^{-10}\),  \(\mathrm{tol}_H=10^{-12}\), and the maximum iteration for DYS is $100$. 

\begin{figure}[htbp]
\centering
\subfloat{\includegraphics[width=0.42\linewidth]{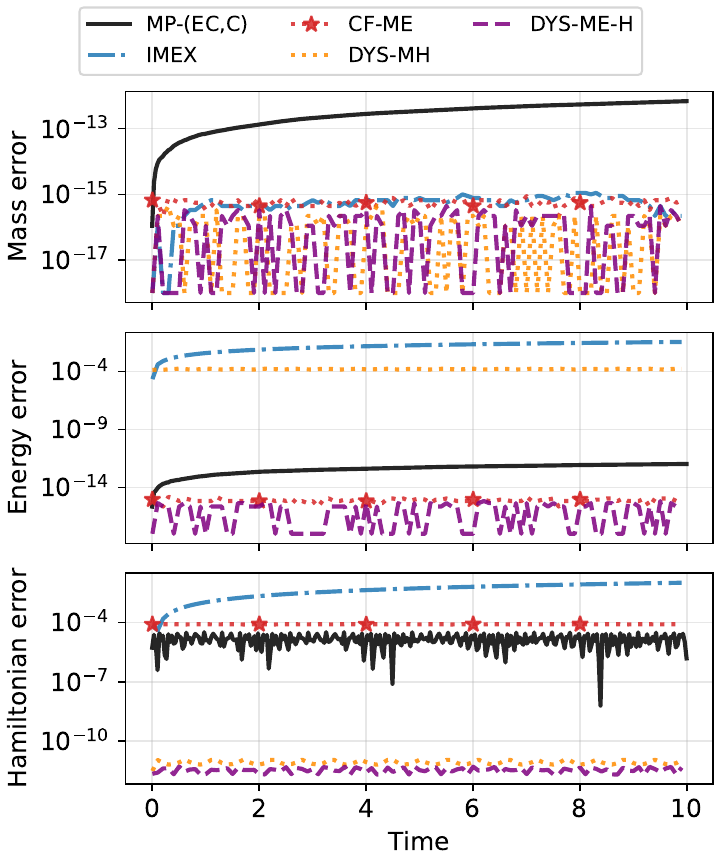}}
\hspace{1cm}
\subfloat{
\includegraphics[width=0.42\linewidth]{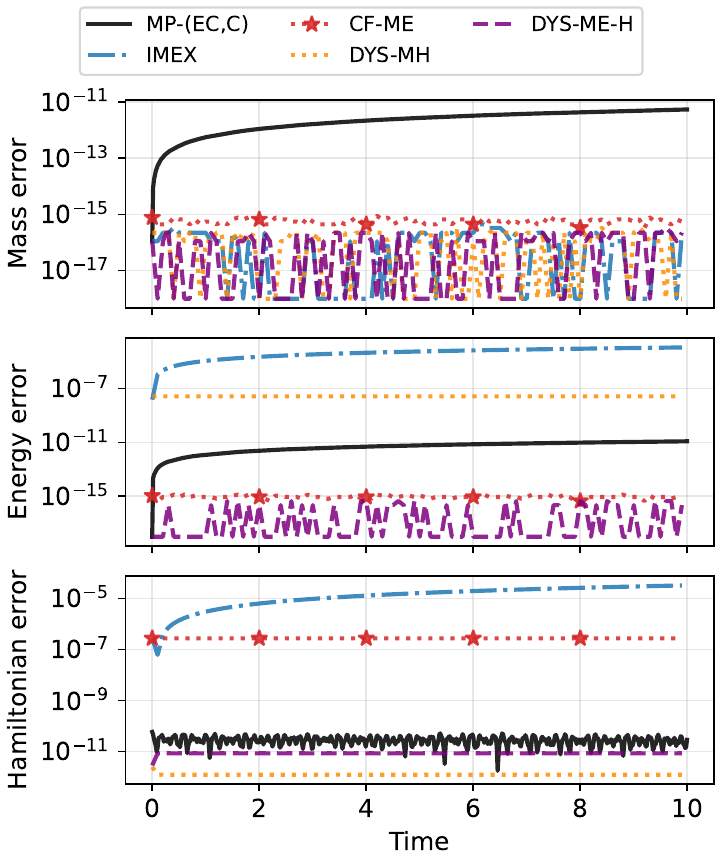}}
\caption{Deviations of the mass, energy, and Hamiltonian from their initial values on coarse and fine meshes using the IMEX-(U,A) baseline with the tolerance $10^{-10}$. Left: coarse mesh ($N=20$); right: fine mesh ($N=80$).}
\label{fig:invariants-n20-80-ncnc}
\end{figure}

Figure \ref{fig:invariants-n20-80-ncnc} compares the relative deviations of  mass, energy, and Hamiltonian from their initial values on a coarse mesh, \(N=20\), and a finer mesh, \(N=80\), for the IMEX-(U,A) baseline. The uncorrected IMEX method exhibits larger drifts in the energy and Hamiltonian, which accumulate over time to reach $10^{-2}$ and $10^{-5}$ for different meshes. The implicit midpoint rule, which conserves mass and energy, also exhibits drifts in Hamiltonian. CF-ME preserves the mass and energy, whereas DYS-MH preserves the mass and Hamiltonian to the prescribed tolerance. Among these methods, DYS-ME-H preserves all three invariants at the discrete level.

\begin{figure}[htpb]
    \centering
        \subfloat{
        \includegraphics[width=0.49\linewidth]{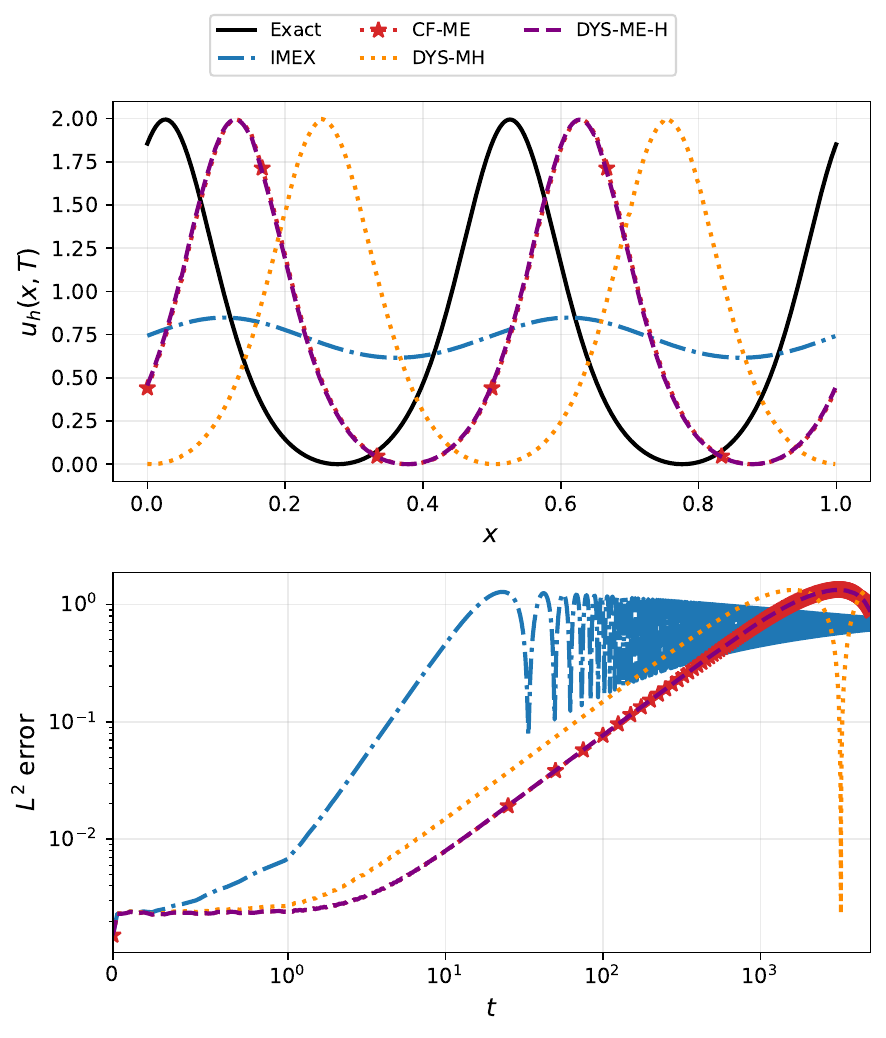}} 
    \hfill
    \subfloat{
        \includegraphics[width=0.49\linewidth]{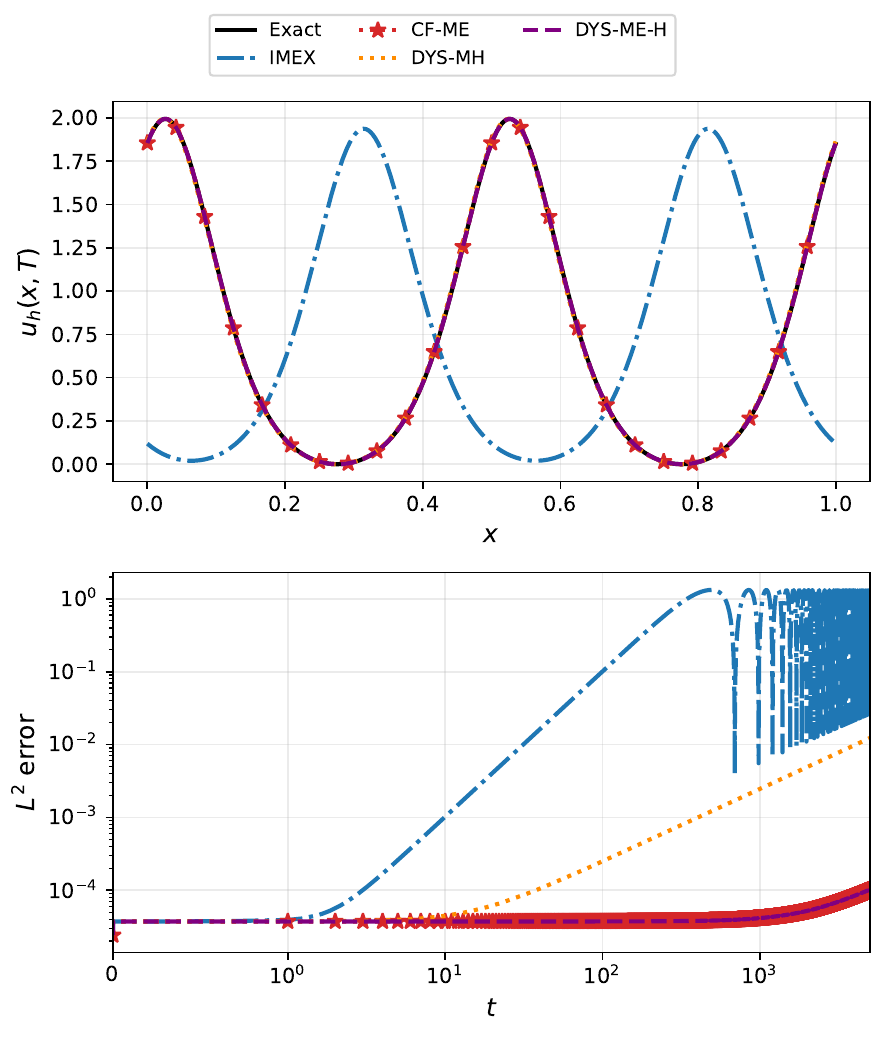}}   
\caption{Long-time solution snapshots at $T=5000$ and the $L^2$ error over time using the IMEX-(U,A) baseline. Left: IMEX-(U,C) baseline; right: IMEX-(U,A) baseline.}
\label{fig:longtime_comparison_T5000}
\end{figure}

We consider a test on a coarser mesh $N=20$ using IMEX-(U,A) for a long time until $T=5000$. The numerical solutions at $T=5000$ and the $L^2$ error over time are shown in Figure~\ref{fig:longtime_comparison_T5000} (left). 
The uncorrected IMEX method exhibits severe numerical dissipation, resulting in a flatter wave profile over time. The CF-ME and DYS corrections preserve the wave profile, with the remaining error primarily due to a phase shift. Motivated by the long-time numerical experiment of \cite{LIU2016776}, we also consider a test with $N=80$, $\Delta t=0.001$, $T=5000$, using IMEX-(U,A) baseline. We compare the numerical solutions at $5000$ and $L^2$ error over time in 
Figure \ref{fig:longtime_comparison_T5000} (right) to examine the accumulation 
of long-time phase error. The uncorrected method also exhibits an increasing phase shift over time. All correction methods preserve the wave profile, with no visually noticeable phase error in the solution plots. At \(T=5000\), the \(L^2\) errors are approximately \(10^{-4}\) for CF-ME and DYS-ME-H, and \(10^{-2}\) for DYS-MH.

\subsection{Effect of the optimization-based correction interval}
As observed in Table \ref{tab:cnoidal-convergence-accuracy-cost-UA-quadrature}, the extra computational cost of CF-ME is minimal, while both DYS-MH and DYS-ME-H corrections add some extra computational time whose ratio decreases as $N$ increases. 
We investigate the effect of applying the DYS-MH and DYS-ME-H corrections
every several time steps.
The same \textit{cnoidal-wave} setting as in Section~\ref{numerical-setup} is used. 
Here $k=2$, $N=20$, and $T=10$. 
The optimization-based correction is performed every \(m\) time steps with
\(m=1,10,50,\) and \(100\), and is always applied at the final time step.
We compare the final-time errors, computational cost, and invariant
preservation for different correction frequencies.

Table~\ref{tab:correction-frequency-comparison-vertical} presents the final-time errors and CPU times for IMEX-(U,C) and IMEX-(U,A) baselines and the corrected methods. Less frequent optimization-based corrections reduce the computational cost across all methods because fewer correction problems are solved. 
For IMEX-(U,C), selected less frequent correction intervals may yield smaller final-time errors than corrections after every step. 
For IMEX-(U,A), less frequent correction gives slightly larger final-time errors in the comparisons.

\begin{table}[htbp]
\centering
\scriptsize
\caption{\(L^2\) errors at \(T=10\) and CPU times for DYS-MH and DYS-ME-H with different correction frequencies, using the IMEX-(U,C) and IMEX-(U,A) baselines.}
\label{tab:correction-frequency-comparison-vertical}
\setlength{\tabcolsep}{3.5pt}
\resizebox{0.9\textwidth}{!}{
\begin{tabular}{ll cc cc cc cc}
\toprule
Method & $m$
& \multicolumn{2}{c}{$N=20$}
& \multicolumn{2}{c}{$N=40$}
& \multicolumn{2}{c}{$N=80$}
& \multicolumn{2}{c}{$N=160$} \\
\cmidrule(lr){3-4}
\cmidrule(lr){5-6}
\cmidrule(lr){7-8}
\cmidrule(lr){9-10}
& &
$L^2$ & CPU (s)
& $L^2$ & CPU (s)
& $L^2$ & CPU (s)
& $L^2$ & CPU (s) \\
\midrule

\multirow{4}{*}{DYS-MH-(U,C)}
& 1    & 2.32E-02 & 4.42& 5.04E-04 & 5.10 & 2.68E-05 & 5.77 & 3.04E-06 & 14.36 \\
& 10   & 1.88E-02 & 1.26 & 4.68E-04 & 2.23 & 2.65E-05 & 4.43 & 3.04E-06 & 10.67 \\
& 50   & 4.13E-03 & 0.85 & 3.19E-04 & 1.75 & 2.49E-05 & 4.05 & 3.04E-06 & 10.37 \\
& 100  & 2.60E-02 & 0.80 & 2.12E-04 & 1.67 & 2.50E-05 & 3.94 & 3.04E-06 & 10.24 \\

\midrule

\multirow{4}{*}{DYS-ME-H-(U,C)}
& 1    & 2.68E-02 & 3.68 & 5.52E-04 & 4.43 & 2.72E-05 & 7.13 & 3.07E-06 & 14.35 \\
& 10   & 2.28E-02 & 1.03  & 5.14E-04 & 1.86 & 2.67E-05 & 4.18  & 3.06E-06 & 10.49 \\
& 50   & 4.62E-03 & 0.80  & 3.58E-04 & 1.65 & 2.50E-05 & 3.81 & 3.04E-06 & 10.15 \\
& 100  & 2.21E-02 & 0.74  & 2.19E-04 & 1.60 & 2.49E-05 & 3.86 & 3.06E-06 & 10.08 \\

\toprule

\multirow{4}{*}{DYS-MH-(U,A)}
& 1    & 1.50E-02 & 4.15 & 5.60E-04 & 5.38 & 4.31E-05 & 5.70 & 4.90E-06 & 14.32\\
& 10   & 1.73E-02 & 1.20 & 6.05E-04 & 2.26 & 4.40E-05 & 4.66 & 4.93E-06 & 10.74 \\
& 50   & 2.74E-02 & 0.83 & 8.16E-04 & 1.75 & 4.77E-05 & 4.08 & 4.93E-06 & 10.27 \\
& 100  & 3.99E-02 & 0.77 & 1.10E-03 & 1.72 & 5.45E-05 & 3.89 & 4.97E-06 & 10.26 \\

\midrule

\multirow{4}{*}{DYS-ME-H-(U,A)}
& 1    & 7.98E-03 & 2.87 & 3.03E-04 & 3.38 & 3.74E-05 & 6.29 & 4.68E-06 & 12.26 \\
& 10   & 1.02E-02 & 0.96  & 3.20E-04 & 1.81  & 3.73E-05 & 4.06  & 4.68E-06 & 10.23 \\
& 50   & 2.04E-02 & 0.77  & 4.68E-04 & 1.66  & 3.78E-05 & 3.84  & 4.67E-06 & 10.08 \\
& 100  & 3.31E-02 & 0.74  & 7.28E-04 & 1.63  & 4.03E-05 & 3.83  & 4.70E-06 & 10.12 \\

\bottomrule
\end{tabular}
}
\end{table}

\begin{figure}[htbp]
\centering
\includegraphics[width=0.95\linewidth]{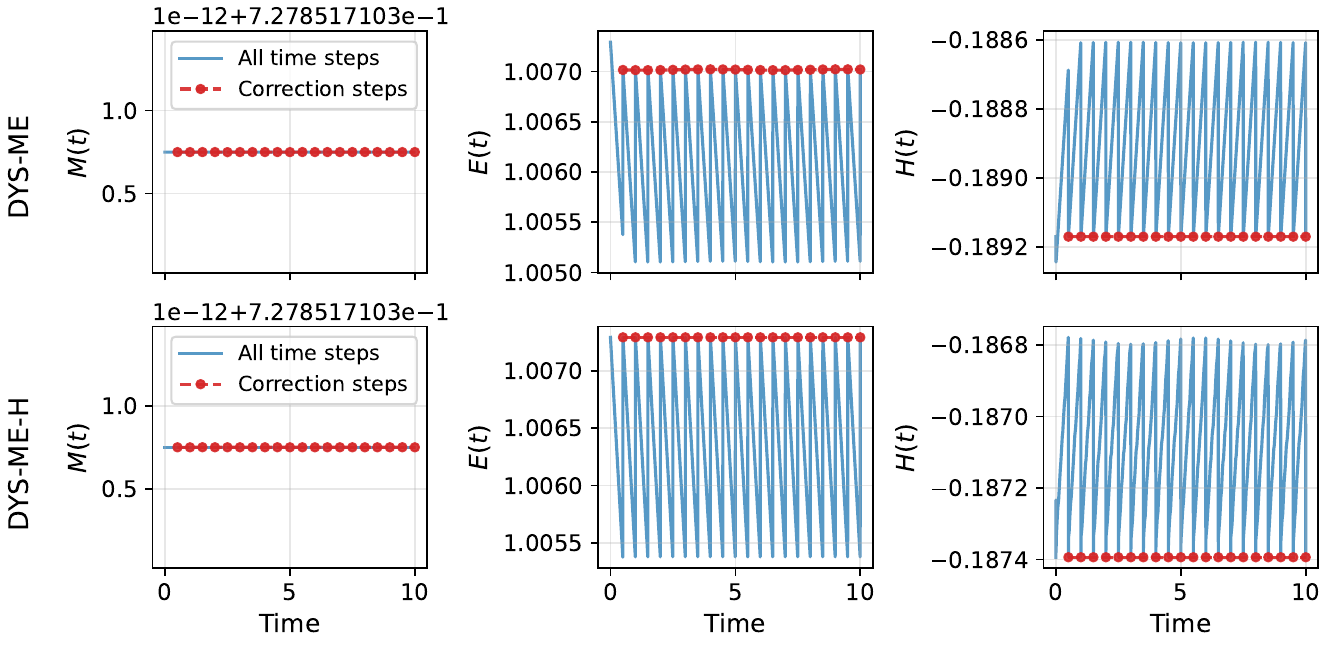}
\caption{Evolution of mass, energy, and the Hamiltonian for the DYS-MH and DYS-ME-H methods applied to the IMEX-(U,A) baseline every \(100\) time steps with $k=2$ and $N=20$. The highlighted points show values immediately after correction.}
\label{fig:periodic-invariant-comparison-ncnc-left}
\end{figure}

Figure~\ref{fig:periodic-invariant-comparison-ncnc-left} compares the invariant histories for applying the corrections every $100$ time steps to IMEX-(U,A). Here, \(\mathrm{tol}=10^{-10}\), \(\mathrm{tol}_H=10^{-12}\), and DYS uses at most \(100\) iterations. Mass remains preserved throughout the computation. When the correction is applied, the invariants deviate from their initial values between correction steps, but are restored close to their initial values whenever the optimization is applied. We observe similar behavior for IMEX-(U,C) baseline, which the plot is omitted here. 

\subsection{Solitary-wave test}
We consider the classical \textit{solitary-wave} solution \cite{karakashian2016}
\begin{equation}
    u_{\mathrm{sol}}(x,t)= A\,\operatorname{sech}^2
    \left(K(x-vt-x_0)\right),
    \label{eq:solitary-wave}
\end{equation}
where $A=1$, $v={A}/{3}$, $K=\sqrt{{A}/(12\epsilon)}$, $x_0=0.5$, and $\epsilon=0.0001$. Although the \textit{solitary-wave} solution is not spatially periodic, its exponential decay allows it to be approximated on a bounded computational domain with periodic boundary conditions, provided that its values near the boundaries are sufficiently small. We restrict the solution to the domain \(\Omega=[0,2]\) and impose periodic boundary conditions at \(x=0\) and \(x=2\), and the initial condition $u_0(x)=u_{\mathrm{sol}}(x,0)$.

We fix the spatial discretization with a uniform mesh with $N=500$. We set $k=5$, $T=1.5$ and  $\Delta t$ to be ${1}/{200}$, ${1}/{400}$, ${1}/{800}$, and ${1}/{1600}$. 
The uncorrected IMEX-(U,A) is compared with CF-ME, DYS-MH, and DYS-ME-H. 
Optimization-based corrections are applied after every time step. The DYS methods use \(\mathrm{tol}=10^{-10}\), \(\mathrm{tol}_H=10^{-12}\), and at most \(100\) iterations. Table~\ref{tab:-solitary-order-verification-upwind-NC} shows third-order temporal convergence for all methods, consistent with the underlying IMEX scheme. CF-MH, DYS-MH and DYS-ME-H all improve the accuracy compared with the uncorrected IMEX method.

\begin{table}[htbp]
\centering
\small
\caption{\(L^2\) errors and convergence rates (reported in parentheses) for the \textit{solitary-wave} problem with \(k=5\) at \(T=1.5\) using IMEX-(U,A) baseline.}
\label{tab:-solitary-order-verification-upwind-NC}

\setlength{\tabcolsep}{4pt}
\resizebox{0.7\textwidth}{!}{%
\begin{tabular}{c@{\hspace{4pt}}ccccc}
\toprule
$\Delta t$
& IMEX
& CF-ME
& DYS-MH
& DYS-ME-H \\
\midrule

1/200
& $1.41\mathrm{E}{-03}$
& $2.36\mathrm{E}{-04}$
& $2.37\mathrm{E}{-04}$
& $2.36\mathrm{E}{-04}$ \\

1/400
& $2.12\mathrm{E}{-04}\;(2.74)$
& $2.82\mathrm{E}{-05}\;(3.07)$
& $2.82\mathrm{E}{-05}\;(3.07)$
& $2.82\mathrm{E}{-05}\;(3.07)$ \\

1/800
& $2.85\mathrm{E}{-05}\;(2.89)$
& $3.34\mathrm{E}{-06}\;(3.08)$
& $3.34\mathrm{E}{-06}\;(3.08)$
& $3.34\mathrm{E}{-06}\;(3.08)$ \\

1/1600
& $3.66\mathrm{E}{-06}\;(2.96)$
& $4.05\mathrm{E}{-07}\;(3.05)$
& $4.05\mathrm{E}{-07}\;(3.05)$
& $4.05\mathrm{E}{-07}\;(3.05)$ \\
\bottomrule
\end{tabular}
}
\end{table}

\section{Conclusions} 
In this work, we developed optimization-based invariant corrections for IMEX–LDG discretizations of the gKdV equation. We derived the CF-ME method to enforce both the mass and energy constraints through closed-form projections. We also designed the DYS-MH algorithm for mass-Hamiltonian conservation and the ADMM-MEH and DYS-ME-H algorithms to preserve mass, energy, and the Hamiltonian simultaneously. 
The efficiency and accuracy were verified numerically using \textit{cnoidal-wave} and \textit{solitary-wave} benchmarks. 
All these optimization-based corrections preserve the prescribed conservation laws and retain the convergence order of the underlying IMEX discretization. 
In the long time simulations, the optimization-based invariant corrections can reduce the damping of wave amplitude and keep the wave profile much closer to the exact solution when compared with the uncorrected IMEX method. Among the optimization-based methods, CF-ME is the most efficient, requiring approximately 5\% additional CPU time compared with the uncorrected IMEX method. The optimization-based structure-preserving framework is flexible with respect to the choice of numerical fluxes and underlying spatial discretizations. Future work will extend this framework to other dispersive PDEs with multiple invariants.

\section*{Acknowledgments}
The authors thank Xiangxiong Zhang for insightful discussions. The work of Yulong Xing was partially supported by the NSF grant DMS-2309590. 

\section*{Declaration of AI Assistance}
AI tools were used to assist with code drafting and debugging. 
The authors reviewed the generated code and validated it against analytical benchmarks. The authors assume full responsibility for the content.

\bibliographystyle{plain}
\bibliography{mybib}

\end{document}